\documentclass[11pt,a4paper,reqno]{amsart}
\usepackage{microtype}
\usepackage[left=25.4mm,textwidth=160mm,top=34.5mm,textheight=220mm,
headheight=14pt,headsep=10pt,footskip=17pt]{geometry}
\usepackage{amsmath,amssymb,amsthm,mathtools,enumitem,booktabs,tabularx,array,tikz-cd,needspace,graphicx}
\usetikzlibrary{nfold}
\usepackage{xcolor}
\usepackage[colorlinks=true,linkcolor=red,citecolor=blue,urlcolor=black,linktoc=all]{hyperref}
\makeatletter
\renewcommand*{\tocsection}[3]{%
	\indentlabel{\@ifnotempty{#2}{\ignorespaces#1 #2\textcolor{black}{.}\quad}}%
	\textcolor{black}{#3}}

\renewcommand*{\@biblabel}[1]{\@ifnotempty{#1}{[\textcolor{blue}{#1}]}}
\newcommand*{\paperref}[3][]{#2~\ref{#3}%
	\@ifnotempty{#1}{\textup{(\hyperref[#3]{#1})}}}
\newcommand*{\titlefootnotefont}{\fontencoding{T1}\fontfamily{ptm}\fontsize{8}{10}\selectfont}
\RenewDocumentEnvironment{abstract}{+b}{\gdef\paperabstract{#1}}{}
\renewcommand*{\@maketitle}{%
	\begin{center}
		{\Large\bfseries\@title\par}
		\vspace{.65\baselineskip}
		{\normalfont\normalsize\def\and{\qquad}\authors\par}
	\end{center}
	\medskip
	\begin{list}{}{\leftmargin=10mm \rightmargin=10mm
			\listparindent=12pt \itemindent=0pt \parsep=0pt \topsep=0pt}
		\item[]\centerline{\bfseries\abstractname}
		\smallskip\indent\paperabstract\par
	\end{list}%
	\begingroup
		\let\@makefnmark\relax
		\footnotetext[0]{\titlefootnotefont
			\subjclassname: \@subjclass.\par
			Keywords: \@keywords.}%
	\endgroup}
\renewcommand*{\uppercasenonmath}[1]{}
\def\ps@headings{\ps@empty
	\def\@evenhead{\normalfont\small\thepage\hfil}%
	\def\@oddhead{\normalfont\small\shorttitle\hfil\thepage}%
	\let\@mkboth\markboth}
\makeatother
\newcommand*{\condref}[1]{\ensuremath{(\hyperlink{condition-#1}{#1})}}
\newcommand*{\mainthmref}[1]{\hyperlink{main-theorem-#1}{\textcolor{black}{#1}}}
\setlist[enumerate,1]{label=\textup{(\arabic*)},leftmargin=2.5em,itemsep=1pt,topsep=3pt}
\allowdisplaybreaks[2]
\numberwithin{equation}{section}
\newtheorem*{maintheoremA}{\hypertarget{main-theorem-A}{Theorem A}}
\newtheorem*{maintheoremB}{\hypertarget{main-theorem-B}{Theorem B}}
\AddToHook{env/theorem/before}{\Needspace{4\baselineskip}}
\AddToHook{env/corollary/before}{\Needspace{4\baselineskip}}

\newtheorem{theorem}{Theorem}[section]
\newtheorem{proposition}[theorem]{Proposition}
\newtheorem{lemma}[theorem]{Lemma}
\newtheorem{corollary}[theorem]{Corollary}
\newtheorem{definition}[theorem]{Definition}
\theoremstyle{definition}
\newtheorem{remark}[theorem]{Remark}
\newcommand{\SH}{\mathrm{SH}}
\renewcommand{\P}{\mathcal{P}}
\newcommand{\A}{\mathcal A}\newcommand{\B}{\mathcal B}
\newcommand{\C}{\mathcal C}\newcommand{\T}{\mathcal T}
\newcommand{\F}{\mathcal F}\newcommand{\HH}{\mathcal H}
\newcommand{\Db}{D^b}
\newcommand{\DW}[2]{\mathcal D_{#1}^{#2}}

\DeclareMathOperator{\Hom}{Hom}\DeclareMathOperator{\Ext}{Ext}
\DeclareMathOperator{\im}{Im}

\DeclareMathOperator{\Cone}{Cone}
\hypersetup{pdftitle={Derived equivalence via tilting and local realization for proper abelian subcategories},pdfauthor={Wei Hu, Junpeng Ren, and Zheng-Gang Wu}}
\title[Derived equivalence via tilting and local realization for proper abelian subcategories]{Derived equivalence via tilting and local realization\\for proper abelian subcategories}
\author{Wei Hu}
\author{Junpeng Ren}
\author[Zheng-Gang Wu]{Zheng-Gang Wu\textsuperscript{*}}
\date{November 18, 2026}

\begin{document}
	\begin{abstract}
		Let $\A$ be an extension-closed proper abelian subcategory of a triangulated category $\C$. Suppose that $\A$ is essentially small and that $\C$ admits a Beilinson filtered enhancement. For an integer $\ell\ge 1$, assume that $\Hom_{\C}(\Sigma^i\A,\A)=0$ for $1\le i\le\ell+1$. We construct a local realization functor $R_\ell\colon D^b(\A)^{[-\ell,0]}\to\Sigma^\ell\A*\cdots*\A$. We prove that $R_\ell$ is dense if and only if it is an extriangulated equivalence. 
		When $\C$ is Krull--Schmidt and $\Hom_{\C}(\Sigma^i\A,\A)=0$ for $1\le i\le 4$, let $\B$ be the J{\o}rgensen tilt of $\A$ with respect to a torsion pair. We give necessary and sufficient
		conditions for a derived equivalence between $\A$ and $\B$ induced by the local realization functor $R_1$.
	
	\end{abstract}
	\subjclass[2020]{Primary 18G80, Secondary 18E40, 18E10}
	\keywords{proper abelian subcategory, torsion pair, HRS tilting,
		Yoneda extension, realization functor, Beilinson filtered enhancement}
	\maketitle
	\begingroup
	\renewcommand{\thefootnote}{\fnsymbol{footnote}}
	\footnotetext[1]{\titlefootnotefont Corresponding author.}
	\endgroup
	\tableofcontents
	
	\section{Introduction}\label{sec:intro}
	Let $\C$ be a triangulated category with shift functor
	$\Sigma$. J{\o}rgensen introduced the notion of \emph{proper abelian subcategory} $\A$ of $\C$ whose short exact sequences are precisely the triangles in $\C$ with terms in $\A$ \cite{Jorgensen, Jorgensen2022}. In \cite{Jorgensen}, J{\o}rgensen developed the tilting theory for proper abelian subcategories which is a direct generalisation of Happel-Reiten-Smal{\o} tilting of hearts \cite{HRS}. More precisely, let $\A$ be an extension-closed proper abelian subcategory of a Krull--Schmidt triangulated category $\C$. We say that $\A$ satisfies condition $(E_r)$ if
	$$\Hom_{ \C}(\Sigma^i\A, \A)=0 \text{ for all  } 1\leq i\leq r.$$
	In case that $\A$ satisfies $(E_n)$ for some $n\geq 4$, it was proved in \cite[Theorem B]{Jorgensen} that, for each torsion pair $(\T,\F)$ in $\A$, the extension subcategory $\Sigma\F*\T$ is a proper abelian subcategory of $\C$ satisfying $E_{n-1}$, where $*$ is the extension product in $\C$. Here $\Sigma\F*\T$ is called the J{\o}rgensen tilt of $\A$ with respect to the torsion pair $(\T,\F)$.
	
	For the heart $\A$ of a bounded $t$-structure on an algebraic triangulated category $\C$, the algebraic setting provides a realization functor $\Db(\A)\to\C$ \cite[Proposition~3.2]{CR}. \cite[Theorem~B]{CHZ} proved that such a functor is an equivalence if and only if it is dense. For the HRS tilt $\HH$ of the standard heart $\A$ in $\Db(\A)$, \cite[Theorem~A]{CHZ} characterized when the realization functor $\Db(\HH)\to\Db(\A)$ is an equivalence. 
	
	More generally, \cite[Theorem~1.1]{LetzSauter} proved that an extension-closed full subcategory $\A$ of an algebraic triangulated category $\C$ admits a realization functor $\Db(\A)\to\C$ if $\Hom_{\C}(\Sigma^i\A,\A)=0$ for all $i\geq 1$.
	They also characterized the full faithfulness of this functor in terms of the surjectivity of the Yoneda comparison maps \cite[Lemma~2.17]{LetzSauter}.
	
	These results lead to two questions for a proper abelian subcategory $\A$ satisfying $E_r$ with $r<\infty$. How much information about the ambient triangulated category $\C$ does $D^b(\A)$ capture? When does J{\o}rgensen tilt induce a derived equivalence?
	
	Let $\C$ be a triangulated category with a fixed Beilinson filtered enhancement \cite[Appendix, Definition~A.1(a),(c)]{Beilinson}, and let $\A$  be an essentially small extension-closed proper abelian subcategory of $\C$. Every algebraic triangulated category admits such an enhancement \cite[Proposition~3.8]{CR}, but there exists a triangulated category with Beilinson filtered enhancement which is nonalgebraic \cite[Propositions~1 and~4]{Schwede}.
	
	Suppose that $\A$ satisfies $E_{\ell+1}$ for some integer $\ell\ge1$.
	$\DW{\ell}{\A}=\Sigma^\ell\A*\cdots*\A$ inherits from $\C$ an extriangulated structure with negative first extension $\Hom_\C(-,\Sigma^{-1}{-})$. Then $(\Sigma^\ell\A,\DW{\ell-1}{\A})$ is an $s$-torsion pair in $\DW{\ell}{\A}$ \cite[Propositions~3.3 and~3.4]{WF}.
	For each $X\in\DW{\ell}{\A}$, the decomposition triangle for this pair has the form
	$$
	\Sigma^\ell H_\ell^\A(X)\longrightarrow X\longrightarrow X'
	\longrightarrow\Sigma^{\ell+1}H_\ell^\A(X),
	$$
	where $H_\ell^\A(X)\in\A$ and $X'\in\Sigma^{\ell-1}\A*\cdots*\A$.
	Following \cite[Construction~3.5]{WF}, we obtain $H_i^\A(X)$ for $0\le i<\ell$ by repeating this decomposition on $X'$ in $\DW{\ell-1}{\A}$.
	By \cite[Theorem~4.1]{WF}, every triangle $X\to Y\to Z\to\Sigma X$ with $X,Y,Z\in\DW{\ell}{\A}$ induces a long exact sequence in $\A$
	$$
	0\to H_\ell^\A(X)\to H_\ell^\A(Y)\to H_\ell^\A(Z)\to\cdots
	\to H_0^\A(X)\to H_0^\A(Y)\to H_0^\A(Z)\to0.
	$$
	
	For the first main result of this paper, we construct a \emph{local realization functor}
	$$
	R_\ell\colon\Db(\A)^{[-\ell,0]}\longrightarrow\DW{\ell}{\A}
	$$
	with natural isomorphisms $H_i^\A(R_\ell X)\cong H^{-i}(X)$ for $0\le i\le\ell$; see \paperref{Theorem}{thm:local}. For $X,Y\in\A$ and $n\ge0$, denote by $\theta^n_{\A;X,Y}\colon\Ext^n_\A(X,Y)\to\Hom_\C(X,\Sigma^nY)$ the Yoneda comparison map.
	
	\begin{maintheoremA}[= \paperref{Theorem}{thm:thresholds}]
		Assume that $\A$ satisfies $E_{\ell+1}$. Let $R_\ell\colon\Db(\A)^{[-\ell,0]}\to\DW{\ell}{\A}$ be the local realization functor. The following are equivalent.
		\begin{enumerate}[ref=\arabic*]
			\item $R_\ell$ is an extriangulated equivalence.
			\item $R_\ell$ is dense.
			\item For all $X, Y\in\A$ and $2\le n\le\ell+1$, the canonical map
			$\theta^n_{\A;X,Y}$ is surjective.
		\end{enumerate}
	\end{maintheoremA}

	When $\A$ is the heart of a bounded $t$-structure on $\C$, the equivalence $(1)\Leftrightarrow(2)$ in Theorem~A coincides with that in \cite[Corollary~3.7, $(2)\Leftrightarrow(3)$]{LeZhu} for $d=\ell+1$.
	
	The second main result characterises the derived equivalence induced by J{\o}rgensen tilt for proper abelian subcategories. Suppose that $\C$ is Krull--Schmidt
	and that $\A$ satisfies $E_4$.
	A torsion pair $(\T, \F)$ in $\A$ determines the HRS heart $\HH=\F[1]*\T$ in $D^b(\A)$ and the J{\o}rgensen tilt $\B=\Sigma\F*\T$ in $\C$. Theorem~\ref{thm:K} below proves that the restriction of the local realization functor $K=R_1|_\HH\colon\HH\to\B$ is exact and fully faithful. It is an equivalence if and only if the following condition holds.
	$$\condref{P}\quad \theta^2_{\A;T,F}\colon
	\Ext^2_\A(T,F)\longrightarrow\Hom_\C(T,\Sigma^2 F)
	\text{ is surjective for all } T\in \T \text{ and } F\in \F.$$
	
	Under \condref{P}, an exact quasi-inverse of $K$ induces a triangle equivalence $\Db(K^{-1})\colon\Db(\B)\to\Db(\HH)$. The algebraic triangulated structure
	of $D^b(\A)$ gives a realization functor $\rho_{\HH}:D^b(\HH)\to D^b(\A)$.
	
	\begin{maintheoremB}[= \paperref{Theorem}{thm:derived}]
		Assume that \condref{P} holds.
		For the triangle functor $G=\rho_\HH\circ\Db(K^{-1}):\Db(\B)\longrightarrow\Db(\A)$, the following are equivalent.
		\begin{enumerate}
			\item $G$ is a triangle equivalence;
			\item $\A$ is contained in the essential image of $G$;
			\item Every $a\in\A$ admits an exact sequence
			\begin{equation}
				0\longrightarrow F^0\longrightarrow F^1\longrightarrow a
				\longrightarrow T^0\longrightarrow T^1\longrightarrow0,
			\end{equation}
			with $F^i\in\F$, $T^i\in\T$, such that the corresponding class in
			$\Ext^3_\A(T^1,F^0)$ vanishes;
			\item Every $F\to\Sigma T$, for $F\in\F,T\in\T$, factors
			through an object of $\B$;
			\item $\theta^2_{\B;\Sigma F,T}\colon
			\Ext^2_\B(\Sigma F,T)\longrightarrow\Hom_\C(\Sigma F,\Sigma^2 T)$ is surjective for all $T\in \T$ and $F\in \F$;
			\item $\A\subseteq\Sigma^{-1}\B*\B$.
		\end{enumerate}
	\end{maintheoremB}
	When $\C=D^b(\A)$ with its standard filtered enhancement, the J{\o}rgensen tilt coincides with the HRS tilt, and \condref{P} holds automatically by the canonical isomorphism
	$$
	\Ext^2_{\A}(\T,\F)\cong\Hom_{D^b(\A)}(\T,\F[2]).
	$$
	Under our hypotheses, the equivalence of conditions (1)--(3) of Theorem~\mainthmref{B} 	coincides with the corresponding equivalence in \cite[Theorem A]{CHZ}.
	
	This paper is organized as follows.
	\paperref{Section}{sec:prelim} recalls the preliminaries.
	Sections~\ref{sec:construction} and~\ref{sec:derived} prove Theorems~\mainthmref{A} and~\mainthmref{B}, respectively. In \paperref{Section}{sec:tilted-windows} we compare the homology functors before and after tilting; see Theorem~\ref{thm:homology}.
	We relate the local realization functors to the derived equivalence induced by tilting and characterize when a local realization equivalence for $\A$ passes to its J{\o}rgensen tilt $\B$; see \paperref{Proposition}{prop:prop46}.
	
	In \paperref{Section}{sec:examples}, we illustrate the results of Theorems~\mainthmref{A} and~\mainthmref{B} by two examples.
	In the bounded derived category of a finite-dimensional algebra, we give a semisimple proper abelian subcategory $\A$ which is not the heart of any bounded $t$-structure.
	We show that a splitting torsion pair in $\A$ induces a derived equivalence in the sense of Theorem~\mainthmref{B}, whereas interchanging the torsion and torsion-free classes yields that derived equivalence fails; see Propositions~\ref{prop:split-tilt-equivalence} and~\ref{prop:split-tilt-obstruction}.
	
	For the second example, we consider the nonalgebraic triangulated category of bounded spectra with finite homotopy groups.
	We construct a proper abelian subcategory $\A$ satisfying $E_5$ but failing $E_6$.
	In particular, $\A$ cannot be the heart of any $t$-structure.
	Nevertheless, the local realization functor $R_\ell$ is an equivalence of extriangulated categories for every $1\leq\ell\leq4$.
	We further exhibit two nonsplitting torsion pairs in $\A$, both satisfying \condref{P}. The functor $G$ in Theorem~\mainthmref{B} is a triangle equivalence  for one of them but not for the other; see Propositions~\ref{prop:spectra-local} and~\ref{prop:spectra-tilts}.
	
	\section{Preliminaries}\label{sec:prelim}
	Throughout this paper, $\mathcal C$ is a triangulated category with shift functor $\Sigma$, and subcategories are assumed to be full and additive. For subcategories $\mathcal X,\mathcal Y\subseteq
	\mathcal C$, write
	$$
	\mathcal X*\mathcal Y
	=
	\left\{
	Z\in\mathcal C\ \middle|\
	\text{there is a triangle }
	X\longrightarrow Z\longrightarrow Y\longrightarrow\Sigma X,
	\text{where}\ X\in\mathcal X,\ Y\in\mathcal Y
	\right\}.
	$$
	Note that the operation $*$ is associative, and both $\mathcal X$ and
	$\mathcal Y$ are contained in $\mathcal X*\mathcal Y$. 
	
	Let $\A$ be an abelian category. For two objects $X, Y\in \A$ and $n\geq 1$, $\Ext^n_{\A}(X, Y)$ denotes the $n$-th Yoneda extension group of $X$ by $Y$, whose elements are equivalence classes $[\xi]$ of exact sequences
	\[\begin{tikzcd}
		{} & {\xi:0} & Y & {E^n} & \cdots & {E^2} & {E^1} & X & 0.
		\arrow[from=1-2, to=1-3]
		\arrow[from=1-3, to=1-4]
		\arrow[from=1-4, to=1-5]
		\arrow[from=1-5, to=1-6]
		\arrow[from=1-6, to=1-7]
		\arrow[from=1-7, to=1-8]
		\arrow[from=1-8, to=1-9]
	\end{tikzcd}\]
	For $[\xi]\in \Ext^n_{\A}(X, Y)$ and $[\gamma]\in \Ext^m_{\A}(Y, Z)$, the Yoneda product $[\gamma\cup \xi]\in \Ext^{n+m}_{\A}(X, Z)$ is obtained by splicing $\xi$ and $\gamma$.
	
	We write $[1]$ for the shift functor in a bounded derived
	category in order to distinguish it from the shift functor $\Sigma$ in $\C$. Thus $X[1]^i=X^{i+1}$ and $d_{X[1]}=-d_X$. For a chain
	map $u:X\to Y$ we use $\Cone(u)^i=X^{i+1}\oplus Y^i$ with
	differential $\left(\begin{smallmatrix}-d_X&0\\u&d_Y\end{smallmatrix}\right)$
	and projection $\Cone(u)\to X[1]$. 
	
	To deal with the abelian subcategories of triangulated categories that do not arise as hearts of $t$-structures, J{\o}rgensen introduced the notion of a \emph{proper abelian subcategory} in a triangulated category.
	\begin{definition}[{\cite[Definition 2.2 (ii)]{Jorgensen2022}}]
		An abelian subcategory $\A\subseteq\C$ is said to be {\it proper abelian} if the following holds: $0\to A\xrightarrow{\alpha} A'\xrightarrow{\alpha'}A''\to 0$ is a short exact sequence in $\mathcal{A}$ if and only if there is a triangle $A\xrightarrow{\alpha} A'\xrightarrow{\alpha'}A''\to \Sigma A$ in $\C$.
	\end{definition}
	
	Let $\A\subseteq\C$ be a proper abelian subcategory. For $X,Y\in\A$
	and $n\ge1$, following the construction for hearts  in ~\cite[Section~2.1]{CHZ} we define the
	\emph{canonical maps}
	\[\begin{tikzcd}
		{\theta^n=\theta^n_{X,Y}:\Ext^n_{\A}(X,Y)} & {\Hom_{ \C}(X, \Sigma^nY)}, & {[\xi]\mapsto\theta^n(\xi)}.
		\arrow[from=1-1, to=1-2]
	\end{tikzcd}\]
	
	For $n=1$, let $\xi$ be a short exact sequence
	$0\to Y\xrightarrow{f}E\xrightarrow{g}X\to0$ in $\A$.
	Since $\A$ is proper abelian, $\xi$ extends to a distinguished triangle in $\C$
	\[
	Y\xrightarrow{f}E\xrightarrow{g}X
	\xrightarrow{\theta^1_{X,Y}(\xi)}\Sigma Y.
	\]
	We note that $\theta^1_{X,Y}(\xi)$ depends on the equivalence class $[\xi]$.
	
	For $n\ge1$, we assume that $\xi\in \Ext^{n+1}_{\A}(X, Y)$. Write $[\xi]=[\xi_1\cup \xi_2]$ with $[\xi_1]\in\Ext^1_{\A}(Z, Y)$ and $[\xi_2]\in \Ext^n_{\A}(X, Z)$, where the Yoneda product [$\xi_1\cup \xi_2$] is obtained by splicing $\xi_1$ and $\xi_2$. Set $\theta^{n+1}(\xi)=\Sigma^n(\theta^1(\xi_1))\circ\theta^n(\xi_2)$. We note that the morphism $\theta^{n+1}(\xi)$ does not depend on the choice of $\xi_1$ and $\xi_2$.
	
	For the following lemma, we generalize \cite[Lemma~2.1(1),(2)]{CHZ} from heart to proper abelian subcategory.
	
	\begin{lemma}\label{lem:theta}
		Suppose that $\A$ is a proper abelian subcategory in $\C$. Let $n\geq2$. If $\theta^{n-1}_{X,Y}$ is an isomorphism for all
		$X,Y\in\A$, then $\theta^n_{X,Y}$ is injective for all $X,Y\in\A$.
	\end{lemma}
	\begin{proof}
		Let $[\xi]\in\Ext^n_\A(X,Y)$ satisfy $\theta^n_{X,Y}(\xi)=0$.
		Take a short exact sequence $\xi_1:0\to Y\to E\xrightarrow{g}Z\to0$
		such that $[\xi]=[\xi_1\cup\xi_2]$ for some
		$[\xi_2]\in\Ext^{n-1}_\A(X,Z)$. Since $\A$ is proper abelian, $\xi_1$ extends to a
		triangle $Y\to E\xrightarrow{g}Z\xrightarrow{\delta}\Sigma Y$ in $\C$.
		Then we have the following commutative diagram with
		exact rows.
		\[\begin{tikzcd}
			{\Ext_{\A}^{n-1}(X, E)} && {\Ext_{\A}^{n-1}(X, Z)} && {\Ext_{\A}^{n}(X, Y)} \\
			\\
			{\Hom_{\C}(X, \Sigma^{n-1}E)} && {\Hom_{\C}(X, \Sigma^{n-1}Z)} && {\Hom_{\C}(X, \Sigma^{n}Y)}
			\arrow["{\Ext_{\A}^{n-1}(X, g):=g_*}", from=1-1, to=1-3]
			\arrow["{\theta^{n-1}_{X,E}}"', from=1-1, to=3-1]
			\arrow["{[\xi_1\cup-]}", from=1-3, to=1-5]
			\arrow["{\theta^{n-1}_{X,Z}}", from=1-3, to=3-3]
			\arrow["{\theta^{n}_{X,Y}}", from=1-5, to=3-5]
			\arrow["{(\Sigma^{n-1}g)\circ -}"', from=3-1, to=3-3]
			\arrow["{(\Sigma^{n-1}\delta)\circ -}"', from=3-3, to=3-5]
		\end{tikzcd}\]
		Since $(\Sigma^{n-1}\delta)\circ\theta^{n-1}_{X,Z}(\xi_2)
		=\theta^n_{X,Y}(\xi)=0$, exactness of the lower row gives
		$h\in\Hom_\C(X,\Sigma^{n-1}E)$ such that
		$(\Sigma^{n-1}g)\circ h=\theta^{n-1}_{X,Z}(\xi_2)$.
		By surjectivity of $\theta^{n-1}_{X,E}$, there exists
		$\eta\in\Ext^{n-1}_\A(X,E)$ with $\theta^{n-1}_{X,E}(\eta)=h$.
		The left square and injectivity of $\theta^{n-1}_{X,Z}$ give
		$g_*(\eta)=[\xi_2]$. Hence $[\xi]=[\xi_1\cup-](g_*(\eta))=0$
		by exactness of the upper row.
	\end{proof}
	
	Set $E_r$ to be the condition
	$$
	\mathrm{Hom}_{\C}(\Sigma^p\A,\A)=0\qquad\text{for }1\leq p\leq r.
	$$
	For each integer $\ell\geq 0$, set
	$$
	\DW{\ell}{\A}=\Sigma^\ell\A*\cdots*\A.
	$$
	In particular, $\DW{0}{\A}=\A$, and we set $H_0^\A=\mathrm{id}_{\A}$ on $\DW{0}{\A}$.

	Fix $\ell\geq 1$ and suppose that $\A$ is an extension-closed proper abelian
	subcategory of $\C$ satisfying $E_{\ell+1}$.
	By \cite[Construction~3.5 and Theorem~4.1]{WF}, there are additive functors
	$$
	H_i^\A\colon\DW{\ell}{\A}\longrightarrow\A,\qquad 0\leq i\leq\ell.
	$$
	Every triangle $X\to Y\to Z\to\Sigma X$ with $X,Y,Z\in\DW{\ell}{\A}$
	induces a long exact sequence in $\A$
	$$
	\begin{aligned}
		0&\to H_\ell^\A(X)\to H_\ell^\A(Y)\to H_\ell^\A(Z)\\
		&\to H_{\ell-1}^\A(X)\to\cdots\to H_0^\A(Z)\to0.
	\end{aligned}
	$$
	This sequence is natural with respect to morphisms of triangles.
	
	We recall the definition of a Beilinson filtered enhancement.
	\begin{definition}[{\cite[Appendix, Definition~A.1(a),(c)]{Beilinson}}]\label{def:filtered}
		Let $\C$ be a triangulated category with shift functor $\Sigma$.
		A \emph{Beilinson filtered enhancement} of $\C$ consists of a triangulated
		category $\widetilde{\C}$ with shift functor $\widetilde\Sigma$, two strictly
		full triangulated subcategories $\widetilde{\C}(\le0)$ and $\widetilde{\C}(\ge0)$,
		an exact autoequivalence $s\colon\widetilde{\C}\to\widetilde{\C}$ called the
		filtration shift, a natural transformation $\alpha\colon\mathrm{id}_{\widetilde{\C}}\to s$,
		and a triangle equivalence
		$$
		i\colon\C\xrightarrow{\sim}\widetilde{\C}(\le0)\cap\widetilde{\C}(\ge0).
		$$
		For each $p\in\mathbb Z$, let $\widetilde{\C}(\le p)=s^p\widetilde{\C}(\le0)$
		and $\widetilde{\C}(\ge p)=s^p\widetilde{\C}(\ge0)$.
		These data satisfy the following axioms.
		\begin{enumerate}
			\item $\widetilde{\C}(\le0)\subseteq\widetilde{\C}(\le1)$ and
			$\widetilde{\C}(\ge1)\subseteq\widetilde{\C}(\ge0)$.
			For every $M\in\widetilde{\C}$ there are integers $p\le q$ such that
			$M\in\widetilde{\C}(\ge p)\cap\widetilde{\C}(\le q)$.
			\item $\Hom_{\widetilde{\C}}(U,V)=0$ for all
			$U\in\widetilde{\C}(\ge1)$ and $V\in\widetilde{\C}(\le0)$.
			Every $M\in\widetilde{\C}$ fits into a distinguished triangle in
			$\widetilde{\C}$
			$$
			U\longrightarrow M\longrightarrow V\longrightarrow\widetilde\Sigma U,
			$$
			with $U\in\widetilde{\C}(\ge1)$ and $V\in\widetilde{\C}(\le0)$.
			\item For every $M\in\widetilde{\C}$ one has $\alpha_{sM}=s(\alpha_M)$.
			For $U\in\widetilde{\C}(\ge1)$ and $V\in\widetilde{\C}(\le0)$, the maps
			\[
			\Hom_{\widetilde{\C}}(sV,U)\xrightarrow{(\alpha_V)^*}\Hom_{\widetilde{\C}}(V,U)
			\xleftarrow{(\alpha_{s^{-1}U})_*}\Hom_{\widetilde{\C}}(V,s^{-1}U)
			\]
			are isomorphisms.
		\end{enumerate}
	\end{definition}
	
	\begin{remark}\label{truncation}
		For $M\in\widetilde{\C}$ and $p\in\mathbb Z$, there is a filtration
		truncation triangle
		\[
		M_{\ge p}\longrightarrow M\longrightarrow M_{\le p-1}
		\longrightarrow\widetilde\Sigma M_{\ge p}
		\]
		in $\widetilde{\C}$, where $M_{\ge p}\in\widetilde{\C}(\ge p)$ and
		$M_{\le p-1}\in\widetilde{\C}(\le p-1)$. The first arrow is a weak kernel
		of the second and the second a weak cokernel of the first
		\cite[Lemma~1.6(a)]{Balmer}.
	\end{remark}
	
	\begin{lemma}[{\cite[Appendix, Proposition~A.3(i)--(iii)]{Beilinson}, \cite[Proposition~3.3(i)]{PV}}]\label{lem:forgetful-hom}
		Let $\widetilde{\C}$ be a Beilinson filtered enhancement of $\C$.
		\begin{enumerate}[label=\textup{(\roman*)}]
			\item For each $p\in\mathbb Z$, the truncation $M\mapsto M_{\ge p}$
			is right adjoint to the inclusion of $\widetilde{\C}(\ge p)$, and
			$M\mapsto M_{\le p}$ is left adjoint to the inclusion of
			$\widetilde{\C}(\le p)$. Both truncations are exact and preserve
			$\widetilde{\C}(\ge q)$ and $\widetilde{\C}(\le q)$ for every
			$q\in\mathbb Z$. There is a canonical isomorphism, natural in $M$,
			\[
			(M_{\ge p})_{\le q}\cong (M_{\le q})_{\ge p}.
			\]
			
			\item The truncation triangle in \paperref{Remark}{truncation} is
			functorial in $M$ and unique up to isomorphism over $M$. Its two adjunction maps determine the
			connecting morphism uniquely. Following \cite[Remark~5.3]{Lorenzin},
			write
			\[
			\operatorname{gr}^p M=(M_{\ge p})_{\le p}
			\ \in\ \widetilde{\C}(\ge p)\cap\widetilde{\C}(\le p).
			\]
			The functor $\operatorname{gr}^p$ is exact. There is a triangle in $\widetilde{\C}$
			$$
			M_{\ge p+1}\longrightarrow M_{\ge p}\longrightarrow
			\operatorname{gr}^p M\longrightarrow\widetilde\Sigma M_{\ge p+1}.
			$$
			
			\item There is an exact forgetful functor $\omega\colon\widetilde{\C}\to\C$.
			Its restriction to $\widetilde{\C}(\le0)$ is left adjoint to $i$, and
			its restriction to $\widetilde{\C}(\ge0)$ is right adjoint to $i$.
			There are two natural isomorphisms $\omega i\cong\mathrm{id}_{\C}$ and $\omega s\cong\omega$. For $V\in\widetilde{\C}(\le p)$ and
			$U\in\widetilde{\C}(\ge p)$, $\omega$ induces a natural isomorphism
			\[
			\Hom_{\widetilde{\C}}(V,U)\xrightarrow{\ \sim\ }
			\Hom_{\C}(\omega V,\omega U).
			\]
			For every $p\in\mathbb Z$, the composite
			$\Sigma^p\omega\operatorname{gr}^p\colon\widetilde{\C}\to\C$ is exact.
			
			\item On $\widetilde{\C}(\ge p)\cap\widetilde{\C}(\le p)$, the restriction
			of $\omega$ is an equivalence with quasi-inverse $s^p i$.
			For $X,Y\in\C$ and $p,q,r\in\mathbb Z$, the Hom comparison in
			\textup{(iii)} for $p\le q$ and filtration orthogonality for $p>q$
			give the natural isomorphism
			\begin{equation}\label{eq:filtered-pure-hom}
				\Hom_{\widetilde{\C}}\bigl(s^p i(\Sigma^{-p}X),
				\widetilde\Sigma^{r}s^q i(\Sigma^{-q}Y)\bigr)
				\cong
				\begin{cases}
					\Hom_{\C}(X,\Sigma^{r+p-q}Y), & p\le q,\\
					0, & p>q.
				\end{cases}
			\end{equation}
		\end{enumerate}
	\end{lemma}
	
	Every algebraic triangulated category admits a Beilinson filtered
	enhancement \cite[Proposition~3.8]{CR}.
	The stable homotopy category of finite $2$-local spectra is a
	nonalgebraic Krull--Schmidt triangulated category with a Beilinson
	filtered enhancement.\footnote{For nonalgebraicity see
		\cite[Propositions~1 and~4]{Schwede}, for the Krull--Schmidt property
		see \cite[Theorem~2.1 and Corollary~2.2]{Pavesic}, and for the filtered
		enhancement see \cite[Theorem~7]{Modoi} and
		\cite[Proposition~5.4]{Lorenzin}.}
	
	\section{Equivalence between
		\texorpdfstring{$\Db(\A)^{[-\ell,0]}$ and $\DW{\ell}{\A}$}%
		{the derived and extension windows of width ℓ for A}}\label{sec:construction}
	In this section, we construct the local realization functor $R_\ell$ and prove Theorem~\mainthmref{A}, which characterizes when $R_\ell$ is an extriangulated equivalence.

	Let $\A$ be an essentially small extension-closed proper abelian
	subcategory of $\C$ satisfying $E_{\ell+1}$ for some integer $\ell\geq 1$. Fix a Beilinson filtered enhancement of
	$\C$ as in \paperref{Definition}{def:filtered}. For $p\in\mathbb Z$, let $H^p$ denote the standard
	cohomology functor in degree $p$. We use the notion of the following full subcategories
	of $\Db(\A)$.
	\[
	\begin{aligned}
		\Db(\A)^{[-\ell,0]}
		&=\bigl\{\,X\in\Db(\A)\bigm| H^p(X)=0
		\text{ for every }p\notin[-\ell,0]\,\bigr\}.
	\end{aligned}
	\]
	Let $C(\A)$ be the category of cochain complexes in $\A$.
	Consider its full subcategory
	\[
	C(\A)^{[-\ell,0]}
	=\bigl\{\, X\in C(\A)\bigm| X^p=0
	\text{ for every }p\notin[-\ell,0]\,\bigr\}.
	\]
	Denote its corresponding full subcategory in the
	homotopy category $K(\A)$ as $K(\A)^{[-\ell,0]}$. 
	
	For $M\in\widetilde{\C}$ and $p\in\mathbb Z$,
	\paperref[ii]{Lemma}{lem:forgetful-hom} gives the functorial distinguished triangle
	\begin{equation}\label{eq:f-layer}
		M_{\ge p+1}\longrightarrow M_{\ge p}\longrightarrow
		\operatorname{gr}^{p}M\longrightarrow\widetilde\Sigma M_{\ge p+1}.
	\end{equation}
	
	Let $\widetilde{\C}^{[-\ell-1,0]}$ denote the full
	subcategory of $\widetilde{\C}$ given by
	$$
	\widetilde{\C}^{[-\ell-1,0]}
	=\left\{\,M\in\widetilde{\C}\ \middle|\
	\begin{array}{@{}l@{}}
		\operatorname{gr}^p M\simeq 0\text{ for every } p\notin[-\ell-1,0],\\[2pt]
		\text{for each }-\ell-1\le p\le 0\text{ there exists }X^p\in\A\\
		\text{such that }\operatorname{gr}^p M\simeq s^p i(\Sigma^{-p}X^p)
		\text{ in }\widetilde{\C}
	\end{array}\,\right\}.
	$$
	
	The following result identifies $\widetilde{\C}^{[-\ell-1,0]}$ with $C(\A)^{[-\ell-1,0]}$.
	
	\begin{lemma}\label{lem:filtered-complexes}
		There is an additive equivalence
		\[
		\begin{array}{@{}r@{\,}c@{\;}c@{\;}c@{}l@{}}
			c\colon & \widetilde{\C}^{[-\ell-1,0]} & \xrightarrow{\sim}
			& C(\A)^{[-\ell-1,0]} & \\[2pt]
			& M & \longmapsto & c(M), &
			\quad c(M)^p \simeq \Sigma^p\omega\operatorname{gr}^p M .
		\end{array}
		\]
	\end{lemma}
	\begin{proof}
		For $M\in\widetilde{\C}^{[-\ell-1,0]}$ and $p\in\mathbb Z$, write the
		truncation triangle \eqref{eq:f-layer} as
		\[
		M_{\ge p+1}\longrightarrow M_{\ge p}
		\xrightarrow{\pi_p^M}\operatorname{gr}^p M
		\xrightarrow{\partial_p^M}\widetilde\Sigma M_{\ge p+1}.
		\]
		For each $M$ and $-\ell-1\le p\le0$, choose $c(M)^p\in\A$ and fix an
		isomorphism $c(M)^p\cong\Sigma^p\omega\operatorname{gr}^p M$.
		Set $c(M)^p=0$ otherwise.
		For $-\ell-1\le p<0$, consider the following composition
		\[
		\operatorname{gr}^p M
		\xrightarrow{\partial_p^M}\widetilde\Sigma M_{\ge p+1}
		\xrightarrow{\widetilde\Sigma\pi_{p+1}^M}
		\widetilde\Sigma\operatorname{gr}^{p+1} M .
		\]
		Applying $\Sigma^p\omega$, we define $d_M^p\colon c(M)^p\to c(M)^{p+1}$ to be the negative of the
		resulting map. Since $\partial_{p+1}^M\pi_{p+1}^M=0$, we obtain $d_M^{p+1}d_M^p=0$. 
		
		For a morphism $f\colon M\to N$ in $\widetilde{\C}^{[-\ell-1,0]}$, define
		$$
		c(f)^p=\Sigma^p\omega\operatorname{gr}^p(f)\colon c(M)^p\longrightarrow c(N)^p
		\qquad(-\ell-1\le p\le0)
		$$
		and set $c(f)^p=0$ otherwise. By functoriality of the truncation triangles
		\eqref{eq:f-layer} in degrees $p$ and $p+1$, we have
		$$
		d_N^p c(f)^p=c(f)^{p+1}d_M^p\qquad(-\ell-1\le p<0).
		$$
		Thus $c(f)$ is a chain map. 

		We shall use the following vanishing. For $M,N\in\widetilde{\C}^{[-\ell-1,0]}$,
		$-\ell-1\le p\le 0$ and $r=0,1,2$, we have
		\begin{equation*}
			\Hom_{\widetilde{\C}}\bigl(\operatorname{gr}^p M,
			\widetilde\Sigma^r N_{\ge p+r+1}\bigr)=0.
			\tag{$\dagger$}\label{eq:filtered-tail-vanishing}
		\end{equation*}
		Indeed, for $p+r+1\le q\le0$, we have $1\le q-p-r\le\ell+1$.
		Hence \eqref{eq:filtered-pure-hom} and $E_{\ell+1}$ give
		$$
		\Hom_{\widetilde{\C}}\bigl(\operatorname{gr}^p M,
		\widetilde\Sigma^r\operatorname{gr}^q N\bigr)
		\cong\Hom_{\C}\bigl(c(M)^p,\Sigma^{r+p-q}c(N)^q\bigr)=0.
		$$
		Since $N_{\ge q}=0$ for $q>0$, applying
		$\Hom_{\widetilde{\C}}(\operatorname{gr}^p M,\widetilde\Sigma^r{-})$
		to the successive triangles \eqref{eq:f-layer} for $N$ gives
		\eqref{eq:filtered-tail-vanishing} by descending induction on $q$.

		We now prove that $c$ is dense. Let $X\in C(\A)^{[-\ell-1,0]}$.
		We show by descending induction on $p$ that the brutal truncation
		$\sigma^{\ge p}X$ lies in the essential image of $c$ for $-\ell-1\le p\le0$.
		For $p=0$, we have $c(i(X^0))\cong\sigma^{\ge0}X$.
		Suppose that $-\ell\le p\le0$ and fix an isomorphism
		$c(N)\cong\sigma^{\ge p}X$. Then $N_{\ge p}\cong N$.
		Put $P=s^{p-1}i(\Sigma^{1-p}X^{p-1})$. By \eqref{eq:filtered-pure-hom},
		the map $-d_X^{p-1}$ corresponds to a morphism
		$\lambda\colon P\to\widetilde\Sigma\operatorname{gr}^p N$.
		We claim that $\lambda$ lifts to a morphism $\delta\colon P\to\widetilde\Sigma N$.
		\[
		\begin{tikzcd}[column sep={7.6em,between origins}, row sep=1.55em]
			& {s^{p-1}i(\Sigma^{1-p}X^{p-1})} && \\
			{\widetilde{\Sigma}N} & {\widetilde{\Sigma}\operatorname{gr}^p N} & {\widetilde{\Sigma}^2N_{\geq p+1}} & {\widetilde{\Sigma}^2N}
			\arrow["\delta"', dashed, from=1-2, to=2-1]
			\arrow["\lambda", from=1-2, to=2-2]
			\arrow[from=2-1, to=2-2]
			\arrow["{\widetilde{\Sigma}\partial_p^N}"', from=2-2, to=2-3]
			\arrow[from=2-3, to=2-4]
		\end{tikzcd}
		\]
		Under \eqref{eq:filtered-pure-hom}, the following composite corresponds to $d_X^p d_X^{p-1}=0$.
		\[
		s^{p-1}i(\Sigma^{1-p}X^{p-1})\xrightarrow{\lambda}
		\widetilde\Sigma\operatorname{gr}^p N
		\xrightarrow{\widetilde\Sigma\partial_p^N}
		\widetilde\Sigma^2N_{\ge p+1}
		\xrightarrow{\widetilde\Sigma^2\pi_{p+1}^N}
		\widetilde\Sigma^2\operatorname{gr}^{p+1} N.
		\]
		Thus $(\widetilde\Sigma\partial_p^N)\lambda$ factors through $\widetilde\Sigma^2N_{\ge p+2}$.
		\[
		\begin{tikzcd}[column sep={7.6em,between origins}, row sep=1.55em]
			& {s^{p-1}i(\Sigma^{1-p}X^{p-1})} && \\
			{\widetilde{\Sigma}^2N_{\geq p+2}} & {\widetilde{\Sigma}^2N_{\geq p+1}} & {\widetilde{\Sigma}^2\operatorname{gr}^{p+1} N} & {\widetilde{\Sigma}^3N_{\geq p+2}}
			\arrow["h"', dashed, from=1-2, to=2-1]
			\arrow["{(\widetilde{\Sigma}\partial_p^N)\lambda}", from=1-2, to=2-2]
			\arrow[from=2-1, to=2-2]
			\arrow["{\widetilde{\Sigma}^2\pi_{p+1}^N}"', from=2-2, to=2-3]
			\arrow[from=2-3, to=2-4]
		\end{tikzcd}
		\]
		Since $P\cong\operatorname{gr}^{p-1}P$, \eqref{eq:filtered-tail-vanishing}
		with $p-1$ in place of $p$ and $r=2$ gives $h=0$.
		Thus $(\widetilde\Sigma\partial_p^N)\lambda=0$, so there exists
		$\delta\colon P\to\widetilde\Sigma N$ with $(\widetilde\Sigma\pi_p^N)\delta=\lambda$.
		Choose a distinguished triangle
		$$
		N\longrightarrow M\longrightarrow P\xrightarrow{\delta}\widetilde\Sigma N.
		$$
		Since $N\in\widetilde{\C}(\ge p)$ and $P$ is concentrated in filtration degree $p-1$,
		this is the truncation triangle of $M$ at $p$. Thus $M_{\ge p}\cong N$,
		$\operatorname{gr}^{p-1}M\cong P$ and the lower graded pieces vanish.
		In particular, $M\in\widetilde{\C}^{[-\ell-1,0]}$. The differentials in degrees
		$\ge p$ are those of $c(N)$. Since $\lambda$ corresponds to $-d_X^{p-1}$,
		the minus sign in the definition of $d_M^{p-1}$ gives $d_M^{p-1}=d_X^{p-1}$
		under these identifications.
		Hence $c(M)\cong\sigma^{\ge p-1}X$. At the last step, $p=-\ell$,
		we obtain $c(M)\cong X$.
		
		We next prove that $c$ is fully faithful. Fix
		$M,N\in\widetilde{\C}^{[-\ell-1,0]}$. Suppose $f: c(M)\to c(N)$ is a map of cochain complexes. By \paperref[iv]{Lemma}{lem:forgetful-hom}, there is an isomorphism 
		\[
		\operatorname{Hom}_{\widetilde{\mathcal C}}
		(\operatorname{gr}^p M,\operatorname{gr}^p N)
		\cong
		\operatorname{Hom}_{\mathcal A}(c(M)^p,c(N)^p).
		\]
		Thus each $f^p$ determines a unique morphism
		$\bar f^p\colon\operatorname{gr}^p M\to\operatorname{gr}^p N$.
		Starting with $u_1\colon 0\to0$, we proceed by descending induction on $p$.
		Suppose that $u_{p+1}\colon M_{\ge p+1}\to N_{\ge p+1}$ induces
		$\bar f^q$ for $q\ge p+1$. Consider the following diagram.
		\begin{equation}\label{u_p}
			\begin{tikzcd}[column sep={7.6em,between origins}, row sep=1.95em]
				{M_{\geq p+1}} & {M_{\geq p}} & {\operatorname{gr}^p M} & {\widetilde{\Sigma}M_{\geq p+1}} \\
				{N_{\geq p+1}} & {N_{\geq p}} & {\operatorname{gr}^p N} & {\widetilde{\Sigma}N_{\geq p+1}}
				\arrow[from=1-1, to=1-2]
				\arrow["{u_{p+1}}"', from=1-1, to=2-1]
				\arrow["{\pi_p^M}", from=1-2, to=1-3]
				\arrow["{u_p}", dashed, from=1-2, to=2-2]
				\arrow["{\partial_p^M}", from=1-3, to=1-4]
				\arrow["{\bar f^p}", from=1-3, to=2-3]
				\arrow["{\widetilde{\Sigma}u_{p+1}}", from=1-4, to=2-4]
				\arrow[from=2-1, to=2-2]
				\arrow["{\pi_p^N}"', from=2-2, to=2-3]
				\arrow["{\partial_p^N}"', from=2-3, to=2-4]
			\end{tikzcd}
		\end{equation}
		\Needspace{6\baselineskip}
		Since $f^{p+1}d_M^p=d_N^p f^p$, \eqref{eq:filtered-pure-hom} shows that the two composites
		in the right square of \eqref{u_p} agree after postcomposition with $\widetilde\Sigma\pi_{p+1}^N$.
		Thus their difference factors through $\widetilde\Sigma N_{\ge p+2}$.
		By \eqref{eq:filtered-tail-vanishing} with $r=1$, the dashed arrow below is zero.
		\[
		\begin{tikzcd}[column sep={7.6em,between origins}, row sep=1.95em]
			& {\operatorname{gr}^p M} && \\
			{\widetilde{\Sigma}N_{\geq p+2}} & {\widetilde{\Sigma}N_{\geq p+1}} & {\widetilde{\Sigma}\operatorname{gr}^{p+1} N} & {\widetilde{\Sigma}^2N_{\geq p+2}}
			\arrow["0"', dashed, from=1-2, to=2-1]
			\arrow["{\partial_p^N\bar f^p-(\widetilde\Sigma u_{p+1})\partial_p^M}", from=1-2, to=2-2]
			\arrow[from=2-1, to=2-2]
			\arrow["{\widetilde{\Sigma}\pi_{p+1}^N}"', from=2-2, to=2-3]
			\arrow[from=2-3, to=2-4]
		\end{tikzcd}
		\]
		Hence the right square in \eqref{u_p} commutes.
		Applying \textup{(TR3)} to the rotated triangles gives the required morphism $u_p$.

		Finally, we show that $u_p$ is unique. Suppose that
		$u_p'\colon M_{\ge p}\to N_{\ge p}$ also makes \eqref{u_p} commute. The following diagram shows that $u_p-u_p'$ factors through $\operatorname{gr}^p M$.
		\[
		\begin{tikzcd}[column sep={7.6em,between origins}, row sep=1.55em]
			{M_{\geq p+1}} & {M_{\geq p}} & {\operatorname{gr}^p M} & {\widetilde{\Sigma}M_{\geq p+1}} \\
			& {N_{\geq p}}
			\arrow[from=1-1, to=1-2]
			\arrow["{\pi_p^M}", from=1-2, to=1-3]
			\arrow["{u_p-u_p'}"', from=1-2, to=2-2]
			\arrow["{\partial_p^M}", from=1-3, to=1-4]
			\arrow["{\mu}", dashed, from=1-3, to=2-2]
		\end{tikzcd}
		\]
		Indeed, $\mu$ factors through $N_{\geq p+1}$. We only need to show $\pi_p^N\mu=0$.
		\[
		\begin{tikzcd}[column sep={7.6em,between origins}, row sep=1.55em]
			& {\operatorname{gr}^p M} && \\
			{N_{\geq p+1}} & {N_{\geq p}} & {\operatorname{gr}^p N} & {\widetilde{\Sigma}N_{\geq p+1}}
			\arrow[dashed, from=1-2, to=2-1]
			\arrow["\mu", from=1-2, to=2-2]
			\arrow[from=2-1, to=2-2]
			\arrow["{\pi_p^N}"', from=2-2, to=2-3]
			\arrow[from=2-3, to=2-4]
		\end{tikzcd}
		\]
		Consider the following diagram.
		\[
		\begin{tikzcd}[column sep={7.6em,between origins}, row sep=1.55em]
			{M_{\geq p}} & {\operatorname{gr}^p M} & {\widetilde{\Sigma}M_{\geq p+1}} & {\widetilde{\Sigma}M_{\geq p}} \\
			& {\operatorname{gr}^p N}
			\arrow["{\pi_p^M}", from=1-1, to=1-2]
			\arrow["{\partial_p^M}", from=1-2, to=1-3]
			\arrow["{\pi_p^N\mu}"', from=1-2, to=2-2]
			\arrow[from=1-3, to=1-4]
			\arrow["0", dashed, from=1-3, to=2-2]
		\end{tikzcd}
		\]
		The dashed morphism is zero by filtration orthogonality, since
		$\widetilde\Sigma M_{\ge p+1}\in\widetilde{\C}(\ge p+1)$ and
		$\operatorname{gr}^p N\in\widetilde{\C}(\le p)$. Thus $\pi_p^N\mu=0$,
		so $\mu$ factors through $N_{\ge p+1}$. By \eqref{eq:filtered-tail-vanishing}
		with $r=0$, we have $\mu=0$ and hence $u_p=u_p'$.
		At $p=-\ell-1$ we obtain the unique morphism $u\colon M\to N$ with $c(u)=f$.
	\end{proof}
	
	Fix a quasi-inverse
	$L\colon C(\A)^{[-\ell-1,0]}\to\widetilde{\C}^{[-\ell-1,0]}$
	to the equivalence $c$ in \paperref{Lemma}{lem:filtered-complexes}. The following result will show that every short exact sequence in $C(\A)^{[-\ell-1,0]}$ induces a triangle in $\C$.

	\begin{lemma}\label{lem:filtered-extensions}
		Every short exact sequence $e:0\to X\xrightarrow{u}Y\xrightarrow{v}Z\to0$
		in $C(\A)^{[-\ell-1,0]}$ gives a triangle
		\begin{equation}\label{eq:filtered-conflation}
			\omega LX\xrightarrow{\omega L(u)}\omega LY\xrightarrow{\omega L(v)}\omega LZ\xrightarrow{\partial_e}\Sigma\omega LX .
		\end{equation}
		For every commutative diagram of short exact sequences
		\[
		\begin{tikzcd}[column sep=1.75em, row sep=1.35em]
			e\colon  & 0 \arrow[r] & X \arrow[r,"u"] \arrow[d,"a"']
			& Y \arrow[r,"v"] \arrow[d,"b"] & Z \arrow[r] \arrow[d,"d"] & 0 \\
			e'\colon & 0 \arrow[r] & X' \arrow[r,"u'"']
			& Y' \arrow[r,"v'"'] & Z' \arrow[r] & 0
		\end{tikzcd}
		\]
		the triple $(\omega L(a),\omega L(b),\omega L(d))$ is a morphism of the
		corresponding triangles. The connecting morphisms satisfy
		\[
		(\Sigma\omega L(a))\circ\partial_e
		=\partial_{e'}\circ\omega L(d)
		\colon \omega LZ\longrightarrow\Sigma\omega LX'.
		\]
	\end{lemma}
	\begin{proof}
		Complete $Lu$ in $\widetilde{\C}$ to a triangle
		$LX\to LY\xrightarrow{j}M\to\widetilde\Sigma LX$.
		For each $p\in\mathbb Z$, apply the exact functor $\Sigma^p\omega\operatorname{gr}^p$ of \paperref[iii]{Lemma}{lem:forgetful-hom}.
		\[\begin{tikzcd}[column sep=4.4em]
			{X^p} & {Y^p} & {\Sigma^p\omega\operatorname{gr}^pM} & {\Sigma X^p}
			\arrow["{u^p}", from=1-1, to=1-2]
			\arrow["{\Sigma^p\omega\operatorname{gr}^p(j)}", from=1-2, to=1-3]
			\arrow[from=1-3, to=1-4]
		\end{tikzcd}\]
		Since $\A$ is proper abelian, we have  the following commutative diagram of triangles in $\C$ which identifies $\Sigma^p\omega\operatorname{gr}^pM$ with $Z^p$.
		\[\begin{tikzcd}[column sep=4.4em]
			{X^p} & {Y^p} & {\Sigma^p\omega\operatorname{gr}^pM} & {\Sigma X^p} \\
			{X^p} & {Y^p} & {Z^p} & {\Sigma X^p}
			\arrow["{u^p}", from=1-1, to=1-2]
			\arrow[equals, nfold, from=1-1, to=2-1]
			\arrow["{\Sigma^p\omega\operatorname{gr}^p(j)}", from=1-2, to=1-3]
			\arrow[equals, nfold, from=1-2, to=2-2]
			\arrow[from=1-3, to=1-4]
			\arrow["\cong", from=1-3, to=2-3]
			\arrow[equals, nfold, from=1-4, to=2-4]
			\arrow["{u^p}", from=2-1, to=2-2]
			\arrow["{v^p}", from=2-2, to=2-3]
			\arrow[from=2-3, to=2-4]
		\end{tikzcd}\]
		By \paperref[iv]{Lemma}{lem:forgetful-hom},
		$\operatorname{gr}^p M\cong s^p i(\Sigma^{-p}Z^p)$ for every $p$.
		Since $Z^p=0$ outside $[-\ell-1,0]$, we have
		$M\in\widetilde{\C}^{[-\ell-1,0]}$. Under the natural identification
		$cL\cong\mathrm{id}$, the middle square above identifies $c(j)^p$
		with $v^p$. Cokernels of complexes are computed degreewise, so $c(j)$
		and $v$ are both cokernels of $u$. Hence there is a unique isomorphism
		$c(M)\xrightarrow{\sim}Z$ carrying $c(j)$ to $v$. By full faithfulness
		of $c$ it lifts to an isomorphism $M\xrightarrow{\sim}LZ$ carrying
		$j$ to $L(v)$. Applying $\omega$ to the resulting triangle and using
		$\omega\widetilde\Sigma LX\cong\Sigma\omega LX$ gives
		\eqref{eq:filtered-conflation} with connecting morphism $\partial_e$.
		
		To prove naturality, let $(a,b,d)\colon e\to e'$ be a morphism of short
		exact sequences as in the statement. Since $bu=u'a$, axiom \textup{(TR3)}
		completes the following map of triangles in $\widetilde{\C}$.
		\[\begin{tikzcd}
			LX & LY & LZ & {\widetilde{\Sigma}LX} \\
			{LX'} & {LY'} & {LZ'} & {\widetilde{\Sigma}LX'}
			\arrow["{L(u)}", from=1-1, to=1-2]
			\arrow["{L(a)}"', from=1-1, to=2-1]
			\arrow["{L(v)}", from=1-2, to=1-3]
			\arrow["{L(b)}", from=1-2, to=2-2]
			\arrow[from=1-3, to=1-4]
			\arrow["w", dashed, from=1-3, to=2-3]
			\arrow["{\widetilde{\Sigma} L(a)}", from=1-4, to=2-4]
			\arrow["{L(u')}"', from=2-1, to=2-2]
			\arrow["{L(v')}"', from=2-2, to=2-3]
			\arrow[from=2-3, to=2-4]
		\end{tikzcd}\]
		$w\colon LZ\to LZ'$ satisfies
		$wL(v)=L(v')L(b)$. Applying $c$ gives
		\[
		c(w)v=v'b=dv.
		\]
		Each $v^p$ is an epimorphism in $\A$, so $v$ is an epimorphism of
		complexes, which gives $c(w)=d=c(L(d))$, and faithfulness
		of $c$ gives $w=L(d)$. Applying $\omega$ now gives the commutative diagram
		\[
		\begin{tikzcd}[column sep=3.5em,row sep=2.3em]
			\omega LX \arrow[r,"{\omega L(u)}"] \arrow[d,"{\omega L(a)}"'] &
			\omega LY \arrow[r,"{\omega L(v)}"] \arrow[d,"{\omega L(b)}"'] &
			\omega LZ \arrow[r,"{\partial_e}"] \arrow[d,"{\omega L(d)}"'] &
			\Sigma\omega LX \arrow[d,"{\Sigma\omega L(a)}"] \\
			\omega LX' \arrow[r,"{\omega L(u')}"'] &
			\omega LY' \arrow[r,"{\omega L(v')}"'] &
			\omega LZ' \arrow[r,"{\partial_{e'}}"'] &
			\Sigma\omega LX' .
		\end{tikzcd}
		\]
	\end{proof}
	
	The following lemma shows that $\omega L: C(\A)^{[-\ell-1,0]}\longrightarrow\C$ induces a functor $\Db(\A)^{[-\ell-1,0]}\longrightarrow\C$.
	
	\begin{lemma}\label{lem:filtered-localization}
		The functor $\omega L$ identifies chain-homotopic maps and inverts
		quasi-isomorphisms in $C(\A)^{[-\ell-1,0]}$. It induces an additive functor
		\[
		\widehat R:\Db(\A)^{[-\ell-1,0]}\longrightarrow\C .
		\]
	\end{lemma}
	\begin{proof}
		We shall show, first, that $\omega L$ sends null-homotopic maps to zero and,
		second, that it sends quasi-isomorphisms to isomorphisms.
		
		For $A\in\A$ and $-\ell-1\le p<0$, let $D_p(A)$ be the following complex
		$$
		\cdots\longrightarrow0\longrightarrow
		\underset{p}{A}\xrightarrow{1_A}\underset{p+1}{A}
		\longrightarrow0\longrightarrow\cdots .
		$$
		Let $M=L(D_p(A))$. Since $c(M)\cong D_p(A)$, $M\in \widetilde{\C}^{[p, p+1]}$, $\omega\operatorname{gr}^{p+1} M
		\cong\Sigma^{-p-1}A$ and $\omega\operatorname{gr}^{p} M
		\cong\Sigma^{-p}A$. Applying $\omega$ to the truncation triangle
		\eqref{eq:f-layer} gives the following triangle in $\C$.
		\[
		\Sigma^{-p-1}A\longrightarrow\omega L(D_p(A))\longrightarrow
		\Sigma^{-p}A\xrightarrow{-1_{\Sigma^{-p}A}}\Sigma^{-p}A .
		\]
		Indeed, by the definition of $c$ in \paperref{Lemma}{lem:filtered-complexes},
		applying $\Sigma^p$ to the last arrow and taking its negative gives the
		differential $1_A$ of $D_p(A)$. 
		Hence $\omega L(D_p(A))\cong 0$.
		
		Suppose $f: X\to Y$ is a null-homotopic map in $C(\A)^{[-\ell-1,0]}$. Then there is $h^q: X^q\to Y^{q-1}$ such that $f^q=d_Y^{q-1}h^q+h^{q+1}d_X^q$ for any $q\in[-\ell-1, 0]$.
		\[\begin{tikzcd}[column sep=3.15em,row sep=2em]
			\cdots & {X^{q-1}} & {X^{q}} & {X^{q+1}} & \cdots \\
			\cdots & {Y^{q-1}} & {Y^{q}} & {Y^{q+1}} & \cdots
			\arrow[from=1-1, to=1-2]
			\arrow["{d_X^{q-1}}", from=1-2, to=1-3]
			\arrow[from=1-2, to=2-2]
			\arrow["{d_X^{q}}", from=1-3, to=1-4]
			\arrow["{h^q}"', from=1-3, to=2-2]
			\arrow["{f^q}", from=1-3, to=2-3]
			\arrow[from=1-4, to=1-5]
			\arrow["{h^{q+1}}", from=1-4, to=2-3]
			\arrow[from=1-4, to=2-4]
			\arrow[from=2-1, to=2-2]
			\arrow["{d_Y^{q-1}}"', from=2-2, to=2-3]
			\arrow["{d_Y^{q}}"', from=2-3, to=2-4]
			\arrow[from=2-4, to=2-5]
		\end{tikzcd}\]
		Indeed, by the following decomposition, we have 
		$$f=\sum\limits_{p=-\ell-1}^{-1}(X\to D_p(Y^p)\to Y).$$
		\[\begin{tikzcd}[column sep=1.9em,row sep=1.65em]
			{X:} & \cdots & {X^{p-1}} & {X^{p}} & {X^{p+1}} & {X^{p+2}} & \cdots \\
			{D_p(Y^p):} & \cdots & 0 & {Y^{p}} & {Y^{p}} & 0 & \cdots \\
			{Y:} & \cdots & {Y^{p-1}} & {Y^{p}} & {Y^{p+1}} & {Y^{p+2}} & \cdots
			\arrow[from=1-2, to=1-3]
			\arrow["{d_X^{p-1}}", from=1-3, to=1-4]
			\arrow["{d_X^{p}}", from=1-4, to=1-5]
			\arrow["{h^{p+1}d_X^p}"', from=1-4, to=2-4]
			\arrow["{d_X^{p+1}}", from=1-5, to=1-6]
			\arrow["{h^{p+1}}", from=1-5, to=2-5]
			\arrow[from=1-6, to=1-7]
			\arrow[from=2-2, to=2-3]
			\arrow[from=2-3, to=2-4]
			\arrow[equals, nfold, from=2-4, to=2-5]
			\arrow[equals, nfold, from=2-4, to=3-4]
			\arrow[from=2-5, to=2-6]
			\arrow["{d^p_Y}", from=2-5, to=3-5]
			\arrow[from=2-6, to=2-7]
			\arrow[from=3-2, to=3-3]
			\arrow["{d_Y^{p-1}}"', from=3-3, to=3-4]
			\arrow["{d_Y^{p}}"', from=3-4, to=3-5]
			\arrow["{d_Y^{p+1}}"', from=3-5, to=3-6]
			\arrow[from=3-6, to=3-7]
		\end{tikzcd}\]
		The above argument gives $\omega L(D_p(Y^p))\cong 0$, which means $\omega L(f)=0$. 
		
		To prove the second assertion, we first show that $\omega L$ sends acyclic
		complexes to zero. Let $X$ be an acyclic complex in $C(\A)^{[-\ell-1,0]}$.
		We prove this assertion by induction on the number of nonzero terms of $X$. The case of
		$X=0$ is trivial. Suppose $X\ne0$, and let $p$ be its lowest
		nonzero degree. Since $X^{p-1}=0$, $d_X^p$ is monic. There is a short exact sequence of complexes
		$$
		0\longrightarrow D_p(X^p)\longrightarrow X
		\longrightarrow X/D_p(X^p)\longrightarrow0.
		$$
		Since $D_p(X^p)$ and $X$ are acyclic, $X/D_p(X^p)$ is acyclic. Its term in degree $p$ is zero, so it
		has fewer nonzero terms than $X$. By induction, $\omega L$ sends $X/D_p(X^p)$ to zero. Since $\omega L(D_p(X^p))\simeq0$ by the above argument,
		applying \paperref{Lemma}{lem:filtered-extensions} to this short exact
		sequence of complexes gives $\omega LX\cong 0$.

		Let $s\colon X\to Y$ be a quasi-isomorphism in $C(\A)^{[-\ell-1,0]}$. Put
		$$
		D=\bigoplus_{p=-\ell-1}^{-1}D_p(Y^p)
		$$
		and let $q\colon D\to Y$ be the chain map induced by the maps
		$D_p(Y^p)\to Y$ constructed above. Consider the chain map
		$$
		(s,q)\colon X\oplus D\longrightarrow Y.
		$$
		It is an epimorphism in each negative degree. Since $H^0(s)$ is surjective, we have
		$$
		Y^0=\im s^0+\im d_Y^{-1}.
		$$
		Thus $(s,q)$ is also an epimorphism in degree zero. Moreover, $(s,q)$ is a
		quasi-isomorphism since $D$ is acyclic. Hence there is a short exact sequence of complexes
		$$
		0\longrightarrow K\longrightarrow X\oplus D
		\xrightarrow{(s,q)}Y\longrightarrow0,
		$$
		where $K$ is acyclic. By the above argument, $\omega LK\cong0$ and $\omega LD\cong0$.
		Applying \paperref{Lemma}{lem:filtered-extensions} to this short exact sequence,
		we obtain that $\omega L(s,q)$ is an isomorphism. Since $\omega LD\cong0$,
		it follows that $\omega L(s)$ is an isomorphism.

		By additivity, $\omega L$ induces a functor on $K(\A)^{[-\ell-1,0]}$.
		Since good truncation preserves chain homotopies and quasi-isomorphisms, the composite
		$$
		K^b(\A)\xrightarrow{\tau^{\ge-\ell-1}\tau^{\le0}}
		K(\A)^{[-\ell-1,0]}\xrightarrow{\omega L}\C
		$$
		sends quasi-isomorphisms to isomorphisms. By the universal property of localization,
		it induces an additive functor
		$$
		\Db(\A)\longrightarrow\C.
		$$
		Restricting this functor to $\Db(\A)^{[-\ell-1,0]}$ gives the required functor
		$\widehat R$, since $\tau^{\ge-\ell-1}\tau^{\le0}$ restricts to the identity
		on $C(\A)^{[-\ell-1,0]}$.
	\end{proof}
	
	We next show that $\widehat R$ in Lemma~\ref{lem:filtered-localization} preserves triangles in the following sense.
	\begin{lemma}\label{lem:filtered-cone}
		For each complex $X$ in $C(\A)^{[-\ell,0]}$, there is a natural isomorphism
		$\varphi_X:\widehat R(X[1])\xrightarrow{\sim}\Sigma \widehat R X$.
		For each chain map $u:X\to Y$ in $C(\A)^{[-\ell,0]}$, $\widehat{R}$ sends every triangle $X\xrightarrow{u} Y \xrightarrow{j} \Cone(u)\xrightarrow{\pi} X[1]$ to the following triangle in $\C$.
		\begin{equation}\label{eq:filtered-marked-cone}
			\widehat R X\xrightarrow{\widehat R u}\widehat R Y\xrightarrow{\widehat R j}\widehat R\Cone(u)
			\xrightarrow{\varphi_X \widehat R\pi}\Sigma \widehat R X 
		\end{equation}
	\end{lemma}
	\begin{proof}
		Firstly, we construct the isomorphism
		$\varphi_X:\widehat R(X[1])\xrightarrow{\sim}\Sigma \widehat R X$. Note that there is an exact sequence of complexes
		$$
		0\longrightarrow X\xrightarrow{j_1}\operatorname{Cone}(1_X)
		\xrightarrow{\pi_1}X[1]\longrightarrow0
		$$
		where $j_1$ and $\pi_1$ are the canonical inclusion and projection, respectively. Since all three complexes in this sequence lie in $C(\A)^{[-\ell-1, 0]}$, applying Lemmas~\ref{lem:filtered-extensions} and \ref{lem:filtered-localization}, we obtain a triangle
		$$
		\widehat RX\xrightarrow{\widehat R(j_1)}
		\widehat R\operatorname{Cone}(1_X)
		\xrightarrow{\widehat R(\pi_1)}
		\widehat R(X[1])
		\xrightarrow{\partial_{1_X}}\Sigma\widehat RX
		$$
		in $\C$. $\partial_{1_X}$ is an isomorphism since $\widehat R\operatorname{Cone}(1_X)\cong 0$. Let $\varphi_X=-\partial_{1_X}$. Lemma~\ref{lem:filtered-extensions} gives the naturality of $\varphi$ for chain maps. For a morphism in $\Db(\A)^{[-\ell,0]}$, apply this naturality to the two chain maps of a roof supported in $[-\ell,0]$ and invert the image of the quasi-isomorphism.
		
		For each chain map $u:X\to Y$ in $C(\A)^{[-\ell,0]}$, consider the following morphism of short exact sequences
		\[\begin{tikzcd}[ampersand replacement=\&]
			0 \& X \& {\mathrm{Cone}(1_X)} \& {X[1]} \& 0 \\
			0 \& Y \& {\mathrm{Cone}(u)} \& {X[1]} \& 0.
			\arrow[from=1-1, to=1-2]
			\arrow["{j_1}", from=1-2, to=1-3]
			\arrow["u"', from=1-2, to=2-2]
			\arrow["{\pi_1}", from=1-3, to=1-4]
			\arrow["{\begin{psmallmatrix}1&0\\0&u\end{psmallmatrix}}", from=1-3, to=2-3]
			\arrow[from=1-4, to=1-5]
			\arrow[equals, nfold, from=1-4, to=2-4]
			\arrow[from=2-1, to=2-2]
			\arrow["j"', from=2-2, to=2-3]
			\arrow["\pi"', from=2-3, to=2-4]
			\arrow[from=2-4, to=2-5]
		\end{tikzcd}\]
		Applying Lemma~\ref{lem:filtered-extensions} to the bottom row we have the triangle
		\begin{equation}\label{eq:filtered-cone-boundary}
			\widehat RY\xrightarrow{\widehat R(j)}
			\widehat R\operatorname{Cone}(u)
			\xrightarrow{\widehat R(\pi)}
			\widehat R(X[1])
			\xrightarrow{\partial_u}
			\Sigma\widehat RY
		\end{equation}
		in $\C$. Lemma~\ref{lem:filtered-extensions} also gives
		$$
		\partial_u=(\Sigma\widehat R(u))\circ\partial_{1_X}=-(\Sigma\widehat R(u))\circ\varphi_X.
		$$
		Rotating the triangle \eqref{eq:filtered-cone-boundary} and the isomorphism $\varphi_X:\widehat R(X[1])\xrightarrow{\sim}\Sigma \widehat R X$ give the triangle as desired.
	\end{proof}
	
	\begin{definition}\label{def:window-realization}
		Let $\widehat R$ be the additive functor of \paperref{Lemma}{lem:filtered-localization} and set
		\[
		R_\ell := \left.\widehat R\right|_{\Db(\A)^{[-\ell,0]}}
		\colon \Db(\A)^{[-\ell,0]}\longrightarrow\C .
		\]
		We call this restriction the \emph{local realization functor}.
	\end{definition}
	
	The following result will show that the local realization functor $R_{\ell}$ can send a complex in $D^b(\A)^{[-\ell, 0]}$ to an object in $\DW{\ell}{\A}$. Moreover, we can identify homology functors $H_i^\A$ constructed in
	\cite[Construction 3.5]{WF} with usual cohomology functors $H^{-i}$ in $D^b(\A)$ where $0\le i\le\ell$.
	\begin{theorem}\label{thm:local}
		The functor $R_\ell$ takes values in $\DW{\ell}{\A}$ and has the following properties.
		\begin{enumerate}
			\item For every triangle $X\xrightarrow{u}Y\xrightarrow{v}Z
			\xrightarrow{w}X[1]$ with $X,Y,Z\in\Db(\A)^{[-\ell,0]}$,
			there is a triangle in $\C$
			\begin{equation}\label{eq:local-realized-triangle}
				R_\ell X\xrightarrow{R_\ell u}R_\ell Y\xrightarrow{R_\ell v}
				R_\ell Z\xrightarrow{\varphi_X\circ\widehat R(w)}\Sigma R_\ell X .
			\end{equation}
			\item There are natural isomorphisms
			$H_i^\A(R_\ell X)\simeq H^{-i}(X)$ for $0\le i\le\ell$.
		\end{enumerate}
	\end{theorem}
	\begin{proof}
		Firstly, we prove that $R_\ell$ takes values in $\DW{\ell}{\A}$. For any $A\in\A$, we note that there are isomorphisms $
		R_\ell(A[k])\cong\Sigma^kA$ where $ 0\le k\le\ell$. Let $X$ be a complex in $D^b(\mathcal A)^{[-\ell,0]}$. By good truncation, we may assume that $X$ lies in $C(\A)^{[-\ell,0]}$. Brutal truncation gives a short exact sequence of complexes
		$$
		0\longrightarrow \sigma^{\ge1-k}X
		\longrightarrow \sigma^{\ge-k}X
		\longrightarrow X^{-k}[k]\longrightarrow0
		$$
		where $k=0, 1,\dots, \ell$. By Lemmas~\ref{lem:filtered-extensions} and \ref{lem:filtered-localization}, we obtain the triangles 
		$$
		R_\ell(\sigma^{\ge1-k}X)\longrightarrow
		R_\ell(\sigma^{\ge-k}X)\longrightarrow
		\Sigma^kX^{-k}\longrightarrow
		\Sigma R_\ell(\sigma^{\ge1-k}X)
		$$
		in $\C$. The third term $\Sigma^kX^{-k}$ lies in
		$\Sigma^k\A\subseteq\DW{\ell}{\A}$. Since $\sigma^{\ge1}X=0$ and
		$\DW{\ell}{\A}$ is extension closed by \cite[Proposition~3.3]{WF},
		induction on $k$ gives $R_\ell(\sigma^{\ge-k}X)\in\DW{\ell}{\A}$ for $0\leq k\leq\ell$.
		For $k=\ell$, we have $\sigma^{\ge-\ell}X=X$, so $R_\ell X\in\DW{\ell}{\A}$.
		
		Next we prove $(1)$. By good truncation, we may assume that $X$, $Y$ and $Z$ lie in $C(\A)^{[-\ell,0]}$. Represent $u\colon X\to Y$ by a roof
		\[
		X\xleftarrow[\sim]{s}P\xrightarrow{t}Y,
		\qquad u=t\circ s^{-1},
		\]
		where $P\in C(\A)^{[-\ell,0]}$ and $s$ is a quasi-isomorphism. (TR3) gives the following map of triangles
		\[\begin{tikzcd}
			P & Y & {\mathrm{Cone}(t)} & {P[1]} \\
			X & Y & Z & {X[1]}
			\arrow["t", from=1-1, to=1-2]
			\arrow["s"', from=1-1, to=2-1]
			\arrow["j", from=1-2, to=1-3]
			\arrow[equals, nfold, from=1-2, to=2-2]
			\arrow["\pi", from=1-3, to=1-4]
			\arrow["c", dashed, from=1-3, to=2-3]
			\arrow["{s[1]}", from=1-4, to=2-4]
			\arrow["u"', from=2-1, to=2-2]
			\arrow["v"', from=2-2, to=2-3]
			\arrow["w"', from=2-3, to=2-4]
		\end{tikzcd}\]
		which implies $c: \mathrm{Cone}(t)\to Z$ is an isomorphism. Since $X$, $Y$ and $Z$ lie in $C(\A)^{[-\ell, 0]}$, applying Lemma~\ref{lem:filtered-cone} to this diagram and
		\[\begin{aligned}
			(\varphi_X\circ\widehat R(w))\circ\widehat R(c)
			&=\varphi_X\circ\widehat R(w\circ c)\\
			&=\varphi_X\circ\widehat R(s[1])\circ\widehat R(\pi)\\
			&=(\Sigma R_\ell s)\circ\varphi_P\circ\widehat R(\pi)
		\end{aligned}\]
		gives the following commutative diagram.
		\[\begin{tikzcd}
			{R_{\ell}P} & {R_{\ell}Y} & {\widehat{R}(\mathrm{Cone}(t))} & {\Sigma R_{\ell}P} \\
			{R_{\ell}X} & {R_{\ell}Y} & {R_{\ell}Z} & {\Sigma R_{\ell}X}
			\arrow["{R_{\ell}t}", from=1-1, to=1-2]
			\arrow["{R_{\ell}s}"', from=1-1, to=2-1]
			\arrow["{\widehat{R}(j)}", from=1-2, to=1-3]
			\arrow[equals, nfold, from=1-2, to=2-2]
			\arrow["{\varphi_P\circ\widehat{R}(\pi)}", from=1-3, to=1-4]
			\arrow["{\widehat{R}(c)}", from=1-3, to=2-3]
			\arrow["{\Sigma R_{\ell}s}", from=1-4, to=2-4]
			\arrow["{R_{\ell}u}"', from=2-1, to=2-2]
			\arrow["{R_{\ell}v}"', from=2-2, to=2-3]
			\arrow["{\varphi_X\circ\widehat{R}(w)}"', from=2-3, to=2-4]
		\end{tikzcd}\]
		
		Finally, we prove (2). Let $X$ be a complex in $D^b(\A)^{[-\ell, 0]}$. For $0\leq i\leq\ell$, consider the triangle
		$$
		H^{-i}(X)[i]\longrightarrow\tau^{\ge-i}X
		\longrightarrow\tau^{\ge1-i}X
		\longrightarrow H^{-i}(X)[i+1].
		$$
		induced by good truncation. By (1), applying $R_{\ell}$ we obtain the triangle in $\C$.
		$$
		\Sigma^i H^{-i}(X)\longrightarrow R_\ell(\tau^{\ge-i}X)
		\longrightarrow R_\ell(\tau^{\ge1-i}X)
		\longrightarrow\Sigma^{i+1}H^{-i}(X).
		$$
		In particular, when $i=\ell$, this triangle is 
		$$
		\Sigma^{\ell} H^{-\ell}(X)\longrightarrow R_\ell(X)
		\longrightarrow R_\ell(\tau^{\ge1-\ell}X)
		\longrightarrow\Sigma^{\ell+1}H^{-\ell}(X)
		$$
		where $\Sigma^{\ell} H^{-\ell}(X)\in \Sigma^{\ell}\A, R_{\ell}(X)\in \DW{\ell}{\A}$ and $R_\ell(\tau^{\ge1-\ell}X)\in \DW{\ell-1}{\A}$. By \cite[Proposition~3.4 and Construction~3.5]{WF}, there is an isomorphism $H_\ell^\A(R_\ell X)\simeq H^{-\ell}(X)$.
		Repeating the argument on each successive third term, for $i=\ell-1,\ldots,0$, gives
		$H_i^\A(R_\ell X)\simeq H^{-i}(X)$ for every $0\le i\le\ell$.
		Functoriality of truncation and uniqueness of the $s$-torsion pair decompositions prove naturality.
	\end{proof}
	
	\begin{remark}\label{rem:local-extriangulated}
		By \cite[Proposition~3.3]{WF}, $\DW{\ell}{\A}$ is an extriangulated category with the structure inherited from $\C$. $\Db(\A)^{[-\ell,0]}$ also inherits an extriangulated structure from $\Db(\A)$, since it is extension-closed.
		For $X,Z\in\Db(\A)^{[-\ell,0]}$, the assignment $w\mapsto\varphi_X\circ\widehat R(w)$ on $w\colon Z\to X[1]$ is natural in both variables by the naturality of $\varphi$.
		By \paperref[1]{Theorem}{thm:local}, $R_\ell$ is an extriangulated functor in the sense of \cite[Definition~1.14]{Palu}.
	\end{remark}
	
	To prove the density of $R_\ell$, we use the following lemma to lift
	connecting morphisms $X\to\Sigma R_\ell V$ in $\C$ to morphisms
	$X\to V[1]$ in $\Db(\A)$.
	
	\begin{lemma}\label{lem:window-boundaries}
		Let $0\le m\le\ell$. Suppose that $\theta^j_{\A;A,B}$ is surjective
		for all $A,B\in\A$ and $2\le j\le m+1$.
		For every $X\in\A$ and $V\in\Db(\A)^{[-m,0]}$, the map
		\[
		\Hom_{\Db(\A)}(X,V[1])\longrightarrow\Hom_\C(X,\Sigma R_\ell V),
		\qquad f\longmapsto\varphi_V\circ\widehat R(f),
		\]
		is surjective.
	\end{lemma}
	\begin{proof}
		We prove this assertion by induction on $m$.
		
		For the case of $m=0$, the assertion follows from the isomorphism $\theta^1_{X,V}$ after identifying $V$ with $H^0(V)$.
		
		For $m\ge1$, assume the assertion holds for the case of $m-1$ and consider the standard
		truncation triangle
		$$
		H^{-m}(V)[m]\xrightarrow{u}V\xrightarrow{v}\tau^{\ge 1-m}V
		\xrightarrow{w}H^{-m}(V)[m+1].
		$$
		\paperref[1]{Theorem}{thm:local} gives a triangle
		$$
		R_{\ell}(H^{-m}(V)[m])\xrightarrow{R_\ell u}R_{\ell}V
		\xrightarrow{R_\ell v}R_{\ell}(\tau^{\ge 1-m}V)
		\xrightarrow{\varphi_{H^{-m}(V)[m]}\circ\widehat{R}(w)}\Sigma R_{\ell}(H^{-m}(V)[m]).
		$$
		Applying
		$\Hom_{\Db(\A)}(X,-)$ and $\Hom_\C(X,-)$ to the above two
		triangles respectively, we obtain the two
		exact columns below.
		\begingroup
		\small
		\[
		\begin{tikzcd}[ampersand replacement=\&,column sep=8em,row sep=2.2em,cells={inner xsep=1.5pt}]
			{\Hom(X,H^{-m}(V)[m+1])}
			\arrow[r,"{\theta^{m+1}_{X,H^{-m}(V)}}"]\arrow[d]
			\& {\Hom(X,\Sigma^{m+1}H^{-m}(V))}\arrow[d]\\
			{\Hom(X,V[1])}
			\arrow[r,"{\varphi_V\circ\widehat R(-)}"]\arrow[d]
			\& {\Hom(X,\Sigma R_\ell V)}\arrow[d]\\
			{\Hom\bigl(X,(\tau^{\ge 1-m}V)[1]\bigr)}
			\arrow[r,"{\varphi_{\tau^{\ge 1-m}V}\circ\widehat R(-)}"]
			\arrow[d,"{w[1]\circ-}"']
			\& {\Hom\bigl(X,\Sigma R_\ell(\tau^{\ge 1-m}V)\bigr)}\arrow[d,"{\Sigma\!\bigl(\varphi_{H^{-m}(V)[m]}\circ\widehat R(w)\bigr)\circ-}"]\\
			{\Hom(X,H^{-m}(V)[m+2])}
			\arrow[r,"{\theta^{m+2}_{X,H^{-m}(V)}}"]
			\& {\Hom(X,\Sigma^{m+2}H^{-m}(V)).}
		\end{tikzcd}
		\]
		\endgroup
		For the horizontal maps, the first is surjective by assumption, the third is surjective by the induction hypothesis and the fourth is injective by Lemma~\ref{lem:theta}. We shall show the above diagram commutes, then $\varphi_V\circ\widehat R(-)$ is surjective as desired by the Four Lemma.
		
		The naturality of $\varphi$ in Lemma~\ref{lem:filtered-cone} determines the first two squares commute.
		
		For the last square, let $f$ be a morphism in $\Hom_{D^b(\A)}(X, (\tau^{\geq 1-m}V)[1])$. 
		Suppose $V\in C(\A)^{[-m, 0]}$. Consider the following short exact sequence in $\A$
		$$
		0\longrightarrow H^{-m}(V)\xrightarrow{\iota}V^{-m}
		\longrightarrow\im d_V^{-m}\longrightarrow 0.
		$$
		Let $\delta:\im d_V^{-m}\to H^{-m}(V)[1]$ be its connecting morphism in $\Db(\A)$. Let $\pi: V\to V^{-m}[m]$ be the canonical projection. Then (TR3) gives $q: \tau^{\geq 1-m}V\to \mathrm{Im}d_V^{-m}[m]$ such that $\delta[m]q=w$.
		\[\begin{tikzcd}
			{H^{-m}(V)[m]} & V & {\tau^{\geq 1-m}V} & {H^{-m}(V)[m+1]} \\
			{H^{-m}(V)[m]} & {V^{-m}[m]} & {\mathrm{Im}d_V^{-m}[m]} & {H^{-m}(V)[m+1]}
			\arrow["u", from=1-1, to=1-2]
			\arrow[equals, nfold, from=1-1, to=2-1]
			\arrow["v", from=1-2, to=1-3]
			\arrow["\pi", from=1-2, to=2-2]
			\arrow["w", from=1-3, to=1-4]
			\arrow["q", dashed, from=1-3, to=2-3]
			\arrow[equals, nfold, from=1-4, to=2-4]
			\arrow["{\iota[m]}"', from=2-1, to=2-2]
			\arrow[from=2-2, to=2-3]
			\arrow["{\delta[m]}", from=2-3, to=2-4]
		\end{tikzcd}\] 
		The following calculation proves that the last square commutes.
		$$
		\begin{aligned}
			\theta^{m+2}(w[1]\circ f)
			&\overset{(1)}{=}\Sigma^{m+1}\theta^1(\delta)\circ\theta^{m+1}(q[1]\circ f)\\
			&\overset{(2)}{=}\Sigma^{m+1}\theta^1(\delta)\circ\varphi_{\mathrm{Im}d_V^{-m}[m]}\circ\widehat{R}(q[1])\circ\widehat{R}(f)\\
			&\overset{(3)}{=}\Sigma^{m+1}\theta^1(\delta)\circ(\Sigma R_\ell q)
			\circ\varphi_{\tau^{\ge1-m}V}\circ\widehat R(f)\\
			&\overset{(4)}{=}\Sigma\!\left(\Sigma^m\theta^1(\delta)\circ R_{\ell}q\right)
			\circ\varphi_{\tau^{\ge1-m}V}\circ\widehat R(f)\\
			&\overset{(5)}{=}\Sigma\!\left(\varphi_{H^{-m}(V)[m]}\circ\widehat{R}(\delta[m])\circ R_{\ell}q\right)
			\circ\varphi_{\tau^{\ge1-m}V}\circ\widehat R(f)\\
			&\overset{(6)}{=}\Sigma\!\left(\varphi_{H^{-m}(V)[m]}\circ\widehat R(w)\right)
			\circ\varphi_{\tau^{\ge1-m}V}\circ\widehat R(f).
		\end{aligned}
		$$
		\begin{enumerate}[nosep]
			\item \strut Yoneda product formula and $w=\delta[m]q$.
			\item \strut Definition of $\theta^{m+1}$ given by the assumption.
			\item \strut Naturality of $\varphi$ with respect to $q$.
			\item \strut Trivial.
			\item \strut Definition of $\theta^{1}$ given by the assumption.
			\item \strut  $w=\delta[m]q$.
		\end{enumerate}
	\end{proof}
	
	We now prove Theorem~\mainthmref{A}.
	\begin{theorem}
		\label{thm:thresholds}
		Let $R_\ell\colon\Db(\A)^{[-\ell,0]}\to\DW{\ell}{\A}$ be the local realization functor. The following are equivalent.
		\begin{enumerate}[ref=\arabic*]
			\item\label{it:window-equivalence} $R_\ell$ is an extriangulated equivalence.
			\item\label{it:window-density} $R_\ell$ is dense.
			\item\label{it:window-surjectivity} For all $X, Y\in\A$ and $2\le n\le\ell+1$, the canonical map
			$\theta^n_{\A;X,Y}$ is surjective.
		\end{enumerate}
	\end{theorem}
	\begin{proof}
		\(\boldsymbol{(2)\Rightarrow(3)}\). Suppose that $R_{\ell}$ is dense. For $2\le n\le\ell+1$, we rewrite the canonical map $$\theta^n_{\A;X,Y}: \Ext^n_{\A}(X, Y)\to \Hom_{ \C}(X, \Sigma^nY).$$ 
		For any morphism $\delta: X\to \Sigma^n Y$, complete $\delta$ in a triangle 
		$$
		\Sigma^{n-1}Y\longrightarrow M\longrightarrow X
		\xrightarrow{\delta}\Sigma^nY
		$$
		in $\C$.
		We have $\Sigma^{n-1}Y\in \Sigma^{n-1}\A, X\in\A\subseteq\DW{n-2}{\A}$ and $M\in\DW{n-1}{\A}$. By \cite[Proposition~3.4 and Construction~3.5]{WF}, we obtain $H_{n-1}^{\mathcal A}(M)\cong Y, H_0^{\mathcal A}(M)\cong X$ and $H_{i}^{\A}(M)\cong 0$ for all $1\leq i\leq n-2$. Since $R_{\ell}$ is dense, choose $Z\in D^b(\A)^{[-\ell, 0]}$ such that there is an isomorphism $\psi: R_{\ell}(Z)\cong M$. By Theorem~\ref{thm:local} (2), we have isomorphisms $H^{1-n}(Z)\cong Y$, $H^0(Z)\cong X$ and $H^{i}(Z)\cong 0$ for all $i\notin \{1-n, 0\}$ in $D^b(\A)^{[-\ell, 0]}$. Then there is a triangle
		$$
		Y[n-1]\longrightarrow Z\longrightarrow X
		\xrightarrow{\eta}Y[n]
		$$
		in $D^b(\A)$. Applying Lemma~\ref{lem:filtered-cone} and Theorem~\ref{thm:local} (1) to the triangle $Y[n-1]\longrightarrow Z\longrightarrow X
		\xrightarrow{\eta}Y[n]$, we obtain a triangle $\Sigma^{n-1}Y\longrightarrow R_{\ell}Z\longrightarrow X
		\xrightarrow{\varphi_{Y[n-1]}\circ\widehat{R}(\eta)}\Sigma^n Y$. We note that there is a canonical isomorphism 
		$$\Hom_{D^b(\A)}(X, Y[n])\cong \Ext^n_{\A}(X, Y).$$ Then we have $\varphi_{Y[n-1]}\circ\widehat{R}(\eta)=\theta^n_{\A;X,Y}(\eta)$. Indeed, for $n=1$, the equality follows from \paperref[1]{Theorem}{thm:local},
		since a short exact sequence in $\A$ uniquely determines its connecting
		morphism in $\C$. For $n\ge 2$, the equality follows by induction on $n$,
		using the Yoneda product formula for $\theta^n$ and the naturality of
		$\varphi$ in \paperref{Lemma}{lem:filtered-cone}.
		The following isomorphism of triangles gives $\theta^n_{\A;X,Y}(\eta)=\delta$ as desired.
		\[\begin{tikzcd}
			{\Sigma^{n-1}Y} & {R_{\ell}Z} & X & {\Sigma^nY} \\
			{\Sigma^{n-1}Y} & M & X & {\Sigma^nY}
			\arrow[from=1-1, to=1-2]
			\arrow[equals, nfold, from=1-1, to=2-1]
			\arrow[from=1-2, to=1-3]
			\arrow["\psi", from=1-2, to=2-2]
			\arrow["{\theta^n_{\A;X,Y}(\eta)}", from=1-3, to=1-4]
			\arrow[equals, nfold, from=1-3, to=2-3]
			\arrow[equals, nfold, from=1-4, to=2-4]
			\arrow[from=2-1, to=2-2]
			\arrow[from=2-2, to=2-3]
			\arrow["\delta"', from=2-3, to=2-4]
		\end{tikzcd}\]
		
		\smallskip\noindent\(\boldsymbol{(3)\Rightarrow(1)}\).
		Suppose (3) holds. We first prove that
		$R_\ell$ is fully faithful. Since $\A$ is an extension-closed proper
		abelian subcategory, $\theta^1_{\A;X,Y}$ is an isomorphism for all $X,Y\in\A$.
		By \paperref{Lemma}{lem:theta} and induction, $\theta^n_{\A;X,Y}$
		is an isomorphism for $1\le n\le\ell+1$ and is injective for $n=\ell+2$.
		
		For $U,V\in\Db(\A)^{[-\ell,0]}$, we define $\Psi_n: \Hom_{\Db(\A)}(U,V[n])\to \Hom_\C(R_\ell U,\Sigma^nR_\ell V)$
		for $n=-1,0,1$ which are given by
		\[
		h\longmapsto
		\begin{cases}
			\Sigma^{-1}\bigl(\widehat R(h[1])\circ\varphi_U^{-1}\bigr),& n=-1,\\
			R_\ell(h),& n=0,\\
			\varphi_V\circ\widehat R(h),& n=1 .
		\end{cases}
		\]
		We have the following assertions.
		\begin{equation*}
			\Psi_{-1}\text{ is surjective},\qquad
			\Psi_0\text{ is an isomorphism},\qquad
			\Psi_1\text{ is injective}.
			\tag{*}\label{eq:window-comparisons}
		\end{equation*}
		First if $U=X[i]$ and $V=Y[j]$ with $X,Y\in\A$ and
		$0\le i,j\le\ell$. We have
		$$\Hom_{\Db(\A)}(U, V[n])=\Hom_{\Db(\A)}(X[i], Y[n+j])\cong \Hom_{\Db(\A)}(X, Y[n+j-i])$$
		and
		$$\Hom_{ \C}(R_{\ell}U, \Sigma^nR_{\ell}V)\cong \Hom_{ \C}(X, \Sigma^{n+j-i}Y),$$
		where $-\ell-1\leq n+j-i\leq \ell+1$. When $-\ell-1\leq n+j-i<0$, $\Hom_{\Db(\A)}(X, Y[n+j-i])$ and $\Hom_{ \C}(X, \Sigma^{n+j-i}Y)$ both vanish since property of canonical $t$-structure in derived category and $E_{\ell+1}$. When $n+j-i=0$, $\Psi_n$ are isomorphisms for $n=-1, 0, 1$. When $0<n+j-i\leq \ell+1$, we have proved  $\Psi_n=\theta^{n+j-i}_{\A;X,Y}$ are isomorphisms.

		We show that these assertions are preserved under extensions in either
		variable. Fix $U$ and consider a triangle
		$V'\to V\to V''\xrightarrow{w}V'[1]$ with its first three terms in
		$\Db(\A)^{[-\ell,0]}$. Apply $\Hom_{\Db(\A)}(U,-)$ to this triangle
		and $\Hom_\C(R_\ell U,-)$ to the triangle of
		\paperref[1]{Theorem}{thm:local}. In degree zero this gives a commutative
		diagram with exact rows
		\begingroup
		\footnotesize
		\[
		\begin{tikzcd}[ampersand replacement=\&,column sep=1.2em,row sep=2.7em,cells={inner xsep=.4pt}]
			{\Hom(U,V''[-1])}\arrow[r]\arrow[d]
			\& {\Hom(U,V')}\arrow[r]\arrow[d,"{R_{\ell,*}}"]
			\& {\Hom(U,V)}\arrow[r]\arrow[d,"{R_{\ell,*}}"]
			\& {\Hom(U,V'')}\arrow[r]\arrow[d,"{R_{\ell,*}}"]
			\& {\Hom(U,V'[1])}\arrow[d]\\
			{\Hom(R_\ell U,\Sigma^{-1}R_\ell V'')}\arrow[r]
			\& {\Hom(R_\ell U,R_\ell V')}\arrow[r]
			\& {\Hom(R_\ell U,R_\ell V)}\arrow[r]
			\& {\Hom(R_\ell U,R_\ell V'')}\arrow[r]
			\& {\Hom(R_\ell U,\Sigma R_\ell V')}.
		\end{tikzcd}
		\]
		\endgroup
		
		Suppose the three assertions hold for $(U,V')$ and $(U,V'')$.
		We apply the Five Lemma as follows.
		\begin{itemize}[leftmargin=2em,topsep=3pt,itemsep=2pt]
			\item For $n=-1$, the second and fourth
			maps are surjective and the fifth is injective. Thus the middle
			map is surjective.
			\item For $n=0$, the first map is surjective, the second and
			fourth are isomorphisms, and the fifth is injective. The middle
			map is an isomorphism.
			\item For $n=1$, the first map is
			surjective and the second and fourth are injective. Thus the middle
			map is injective.
		\end{itemize}
		Dually, these assertions are preserved under extensions in the first variable. Hence $R_\ell$ is fully faithful.
		
		\smallskip
		Next we prove $R_{\ell}$ is dense. We prove by induction on $m$ that every $M\in\DW{m}{\A}$ is
		isomorphic to $R_\ell Z$ for some $Z\in\Db(\A)^{[-m,0]}$.
		For $m=0$, take the stalk complex $M$. For $1\le m\le\ell$, take
		a triangle
		$$
		N\longrightarrow M\longrightarrow X\xrightarrow{\beta}\Sigma N,
		$$
		where $N\in\Sigma^m\A*\cdots*\Sigma\A=\Sigma\DW{m-1}{\A}, X\in\A$.
		Applying the induction hypothesis gives
		$V\in\Db(\A)^{[-m,-1]}$ with $R_\ell V\cong N$. \paperref{Lemma}{lem:window-boundaries} gives a map
		$\delta:X\to V[1]$ such that $\varphi_V\circ\widehat R(\delta)=\beta$.
		Complete it to a triangle
		$V\to Z\to X\xrightarrow{\delta}V[1]$. We have $Z\in \Db(\A)^{[-m,0]}$. Applying \paperref[1]{Theorem}{thm:local}
		gives the upper row in the diagram
		\[
		\begin{tikzcd}[ampersand replacement=\&,column sep=2.8em,row sep=2.4em]
			R_\ell V\arrow[r]\arrow[d,equal]
			\& R_\ell Z\arrow[r]\arrow[d,dashed,"\sim"']
			\& X\arrow[r,"{\varphi_V\circ\widehat R(\delta)}"]\arrow[d,equal]
			\& \Sigma R_\ell V\arrow[d,equal]\\
			R_\ell V\arrow[r]\& M\arrow[r]\& X\arrow[r,"\beta"']\&\Sigma R_\ell V.
		\end{tikzcd}
		\]
		By \textup{(TR3)}, there is an  isomorphism $R_\ell Z\cong M$.
		Thus $R_\ell$ is dense.
		
		By \cite[Proposition~1.15]{Palu}, it remains to show that $\Psi_1$ is surjective, since its injectivity follows from \eqref{eq:window-comparisons}. For any morphism $\xi: R_\ell U\to \Sigma R_\ell V$ with $U, V\in D^b(\A)^{[-\ell, 0]}$, complete it into a triangle
		$$R_\ell V\longrightarrow M\longrightarrow R_\ell U\xrightarrow{\xi}\Sigma R_\ell V,
		$$
		where $R_\ell V$ and $R_\ell U$ both lie in $\DW{\ell}{\A}$. Since $\DW{\ell}{\A}$ is extension-closed and $R_\ell$ is dense, there exists $Y\in D^b(\A)^{[-\ell, 0]} $ such that $M\cong R_\ell Y$. Write the preceding triangle as follows.
		\begin{equation}\label{eq:psi-target-triangle}
			R_\ell V\xrightarrow{R_\ell u}R_\ell Y
			\xrightarrow{b}R_\ell U
			\xrightarrow{\xi}\Sigma R_\ell V
		\end{equation}
		Complete $u: V\to Y$ to a triangle in $D^b(\A)$.
		\begin{equation}\label{eq:psi-cone-triangle}
			V\xrightarrow{u}Y\xrightarrow{t}W\xrightarrow{v}V[1]
		\end{equation}
		We shall prove that $W\in D^b(\A)^{[-\ell, 0]}$. Consider the following long exact sequence.
		$$
		0=H^{-\ell-1}(Y)\longrightarrow H^{-\ell-1}(W)
		\longrightarrow H^{-\ell}(V)
		\xrightarrow{H^{-\ell}(u)}H^{-\ell}(Y)
		$$
		Applying \cite[Theorem~4.1]{WF} to the triangle \eqref{eq:psi-target-triangle} gives the exact sequence
		$$
		0\longrightarrow H_\ell^{\mathcal A}(R_\ell V)
		\xrightarrow{H_\ell^{\mathcal A}(R_\ell u)} H_\ell^{\mathcal A}(R_\ell Y),
		$$
		which implies $H_\ell^{\mathcal A}(R_\ell u)$ is a monomorphism.
		The natural isomorphisms of \paperref[2]{Theorem}{thm:local} give the commutative square
		$$
		\begin{tikzcd}[ampersand replacement=\&,column sep=5em,row sep=2em]
			H_\ell^{\A}(R_\ell V) \arrow[r,"{H_\ell^{\A}(R_\ell u)}"] \arrow[d,"\cong"']
			\& H_\ell^{\A}(R_\ell Y) \arrow[d,"\cong"] \\
			H^{-\ell}(V) \arrow[r,"{H^{-\ell}(u)}"'] \& H^{-\ell}(Y).
		\end{tikzcd}
		$$
		Then $H^{-\ell}(u)$ is a monomorphism. Hence $W\in\Db(\A)^{[-\ell,0]}$.
		
		Applying \paperref[1]{Theorem}{thm:local} to \eqref{eq:psi-cone-triangle} gives the following diagram.
		$$
		\begin{tikzcd}[ampersand replacement=\&,column sep=3.4em,row sep=2em]
			R_\ell V \arrow[r,"{R_\ell u}"] \arrow[d,equal]
			\& R_\ell Y \arrow[r,"b"] \arrow[d,equal]
			\& R_\ell U \arrow[r,"\xi"] \arrow[d,dashed,"R_{\ell} a","\cong"']
			\& \Sigma R_\ell V \arrow[d,equal] \\
			R_\ell V \arrow[r,"{R_\ell u}"']
			\& R_\ell Y \arrow[r,"{R_\ell t}"']
			\& R_\ell W \arrow[r,"{\Psi_1(v)}"']
			\& \Sigma R_\ell V
		\end{tikzcd}
		$$
		By \textup{(TR3)} and the full faithfulness of $R_\ell$, there exists an isomorphism $a\colon U\to W$ such that $R_\ell a$ is an isomorphism. The right square and naturality of $\Psi_1$ in its first variable give
		$$
		\xi=\Psi_1(v)\circ R_\ell a=\Psi_1(v\circ a).
		$$
		Thus $R_\ell$ is an extriangulated equivalence.
	\end{proof}
	
	\begin{remark}\label{l=1}
		Consider the case of $\ell=1$. In the above proof of $\boldsymbol{(3)\Rightarrow(1)}$, if $U=X[i]$ and $V=Y[j]$ with $X, Y\in \A$ and $0\leq i, j\leq \ell$, we have $-2\leq n+j-i\leq 2$. When $-2\leq n+j-i<0$, $\Hom_{\Db(\A)}(X, Y[n+j-i])$ and $\Hom_{ \C}(X, \Sigma^{n+j-i}Y)$ both vanish. When $n+j-i=0$ or $1$, the corresponding map is an isomorphism. $n+j-i=2$ occurs only when $n=j=1$ and $i=0$. In this case, $\Psi_1$ is injective by Lemma~\ref{lem:theta}. After the argument of preserving under extensions, hence the assertions \eqref{eq:window-comparisons} hold automatically without requiring $\boldsymbol{(3)}$; $\A$ being proper abelian is sufficient. So $R_1$ is fully faithful.
		By \paperref{Theorem}{thm:thresholds}, it is dense if and
		only if $\theta^2_{\A;X,Y}$ is surjective for all $X,Y\in\A$.
	\end{remark}
	
	We conclude this section by showing that the local realization functors admit a common extension to $D^b(\A)$.
	
	Let $\A$ be an essentially small extension-closed proper abelian
	subcategory of $\C$, and fix a Beilinson filtered enhancement of
	$\C$. Suppose that $\A$ satisfies $E_{\infty}$, that is, $\Hom_{\C}(\Sigma^i\A, \A)=0$ for all $i\geq 1$. For a complex $X$ in $D^b(\A)$, choose $b\in\mathbb{Z}$ and $\ell\geq 1$ such that $X[b]\in D^b(\A)^{[-\ell, 0]}$. Then we may  define a triangle functor
	$R\colon D^b(\A)\to\operatorname{thick}_{\C}(\A)$ by $R(X)=\Sigma^{-b}R_\ell(X[b])$. We call $R$ the global realization functor. For every integer $\ell\geq 1$, its restriction to $D^b(\A)^{[-\ell, 0]}$ is naturally isomorphic to $R_\ell$.
	\begin{proposition} 
		The following are equivalent.
		\begin{enumerate}
			\item $R$ is a triangle equivalence;
			\item For every $\ell\ge1$, $R_\ell$ is an equivalence;
			\item For every $X,Y\in\A$ and $n\ge2$, the canonical map
			$\theta^n_{\A;X,Y}\colon\Ext^n_{\A}(X,Y)\to\Hom_{\C}(X,\Sigma^nY)$ is surjective. 
		\end{enumerate}
	\end{proposition}
	\begin{proof}
		\smallskip
		\(\boldsymbol{(2)\Leftrightarrow(3)}\). This follows directly from
		\paperref{Theorem}{thm:thresholds}.
		
		\smallskip
		\(\boldsymbol{(1)\Rightarrow(2)}\). 
		Since $R$ is a triangle equivalence and restricts to the inclusion of $\A$ up to natural isomorphism, we have
		$$
		R(\A[\ell]*\cdots*\A)=\Sigma^\ell\A*\cdots*\A=\DW{\ell}{\A}.
		$$
		Hence $R_\ell$ is an equivalence.
		
		\smallskip
		\(\boldsymbol{(2)\Rightarrow(1)}\).
		Let $X$ and $Y$ be in $D^b(\A)$. Choose $b\in\mathbb{Z}$ and $\ell\geq 1$ such that $X[b]$ and $Y[b]$ both lie in $D^b(\A)^{[-\ell, 0]}$. Then we have
		$$
		\begin{aligned}
			\operatorname{Hom}_{D^b(\mathcal A)}(X,Y)
			&\xrightarrow{\ \sim\ }
			\operatorname{Hom}_{D^b(\mathcal A)}(X[b],Y[b])\\
			&\xrightarrow{\ (R_\ell)_*\ }
			\operatorname{Hom}_{\mathcal C}\bigl(R_\ell(X[b]),R_\ell(Y[b])\bigr)\\
			&\xrightarrow{\ \sim\ }
			\operatorname{Hom}_{\mathcal C}(RX,RY),
		\end{aligned}
		$$
		where the composite is the map induced by $R$. The middle arrow is an isomorphism by \textup{(2)}, so $R$ is fully faithful.
		
		To prove that $R$ is dense, we show that its essential image is thick.
		Suppose that $R(X)\cong T\oplus T'$, and let $i\colon T\to R(X)$ and
		$p\colon R(X)\to T$ be the inclusion and projection. Then $p\circ i=1_T$,
		so $e=i\circ p$ is an idempotent on $R(X)$. By fullness, there is an
		endomorphism $\widetilde e$ of $X$ such that $R(\widetilde e)=e$.
		Since $R(\widetilde e^{\,2})=e^2=e=R(\widetilde e)$, faithfulness gives
		$\widetilde e^{\,2}=\widetilde e$. By \cite[Corollary~2.10]{BalmerSchlichting},
		$D^b(\A)$ is idempotent complete. We may therefore choose $X'\in D^b(\A)$ and morphisms
		\[
		X'\xrightarrow{j}X\xrightarrow{q}X',
		\qquad q\circ j=1_{X'},\qquad j\circ q=\widetilde e.
		\]
		The morphisms $p\circ R(j)\colon R(X')\to T$ and
		$R(q)\circ i\colon T\to R(X')$ are inverse. Then $T\cong R(X')$. Hence $R$ is dense and therefore a triangle
		equivalence.
	\end{proof}

	\section{Derived equivalence under tilting}\label{sec:derived}
	In this section, we use $R_1$ to prove Theorem~\mainthmref{B}, which characterizes when a J{\o}rgensen tilt induces a derived equivalence.

	Let $\C$ be a Krull--Schmidt triangulated category with a fixed Beilinson filtered enhancement. Let $\A$ be an extension-closed proper abelian subcategory of $\C$ satisfying $E_4$, and fix a torsion pair $(\T,\F)$ in $\A$. Its tilt $\B=\Sigma\F*\T$ is an extension-closed proper abelian subcategory satisfying $E_3$ with torsion pair $(\Sigma\F,\T)$ \cite[Theorem~B, Lemma~4.3(iv) and Remark~6.1]{Jorgensen}.
	For any $T\in\T$ and $F\in\F$ we define the following conditions:
	$$
	\begin{aligned}
		\raisebox{1.5ex}[0pt][0pt]{\hypertarget{condition-P}{}}(P)\quad &\theta^2_{\A;T,F}\colon
		\Ext^2_\A(T,F)\longrightarrow\Hom_\C(T,\Sigma^2 F)
		\quad\text{is surjective},\\
		\raisebox{1.5ex}[0pt][0pt]{\hypertarget{condition-Q}{}}(Q)\quad &\theta^2_{\B;\Sigma F,T}\colon
		\Ext^2_\B(\Sigma F,T)\longrightarrow\Hom_\C(\Sigma F,\Sigma^2 T)
		\quad\text{is surjective}.
	\end{aligned}
	$$
	The following result gives equivalent characterizations of \condref{P} and \condref{Q} respectively.
	\begin{proposition}\label{prop:geometric}
		For the tilt $\B=\Sigma\F*\T$, we have
		\begin{equation}\label{eq:geometric}
			\condref{P}\Longleftrightarrow\B\subseteq\A*\Sigma\A,\qquad
			\condref{Q}\Longleftrightarrow\A\subseteq\Sigma^{-1}\B*\B.
		\end{equation}
	\end{proposition}
	\begin{proof}
		We only prove the first equivalence, the second can be obtained similarly.
		
		Firstly, assume that \condref{P}. For any object $X\in \B=\Sigma\F*\T$, take the triangle in $\C$ as follows since $\B$ is proper abelian:
		\[
		\Sigma F \to X \to T \to \Sigma^2 F,
		\]
		where $F\in\F$ and $T\in \T$. Since $\theta^2_{\A;T,F}$ is surjective, there is an exact sequence in $\A$:
		\[
		0 \to F \to E_2 \xrightarrow{f} E_1 \to T \to 0.
		\]
		Since $\A$ is proper abelian, applying the octahedral axiom to the composition $E_2\to \mathrm{Im} f\to E_1$, we obtain the following diagram.
		\[
		\begin{tikzcd}[column sep=1.6em,row sep=1.4em]
			{E_2} & K & {\Sigma F} \\
			{E_2} & {E_1} & {\Cone(f)} \\
			& T & T
			\arrow[from=1-1, to=1-2]
			\arrow[equal, from=1-1, to=2-1]
			\arrow[from=1-2, to=1-3]
			\arrow[from=1-2, to=2-2]
			\arrow[dashed, from=1-3, to=2-3]
			\arrow["f"', from=2-1, to=2-2]
			\arrow[from=2-2, to=2-3]
			\arrow[from=2-2, to=3-2]
			\arrow[dashed, from=2-3, to=3-3]
			\arrow[equal, from=3-2, to=3-3]
		\end{tikzcd}
		\]
		Then $X\cong \Cone(f)\in \A*\Sigma\A$.
		
		Conversely, assume that $\B\subseteq\A*\Sigma\A$. To prove \condref{P},
		fix $T\in\T$, $F\in\F$ and a morphism $g:T\to\Sigma^2 F$. Complete it
		to a triangle $\Sigma F\to X\to T\xrightarrow{g}\Sigma^2 F$. Then
		$X\in\Sigma\F*\T=\B\subseteq\A*\Sigma\A$, so there is a triangle
		\[
		E_1 \to X \to \Sigma E_2 \to \Sigma E_1,
		\]
		where $E_1,E_2\in\A$. Let $e:E_1\to T$ be the composite $E_1\to X\to T$. For each $Y\in\A$,
		applying $\Hom_\C(-,Y)$ to the two triangles gives injections
		\[
		\Hom_\C(T,Y)\hookrightarrow\Hom_\C(X,Y)\hookrightarrow\Hom_\C(E_1,Y).
		\]
		Indeed, the preceding terms $\Hom_\C(\Sigma^2 F,Y)$ and
		$\Hom_\C(\Sigma E_2,Y)$ vanish by $E_4$. These two injections yield that $e$ is an epimorphism in $\A$.
		
		Let $K=\ker e$. Then there is a
		triangle $K\to E_1\xrightarrow{e}T\xrightarrow{\partial}\Sigma K$.
		$ge=0$ gives a morphism
		$h:K\to\Sigma F$ such that $g=(\Sigma h)\partial$. Complete $h$ to
		a triangle $F\to E\to K\xrightarrow{h}\Sigma F$. Extension closure
		gives $E\in\A$. Since $\A$ is proper abelian, we have the two short exact sequences in $\A$
		\[
		0 \to F \to E \to K \to 0,
		\qquad
		0 \to K \to E_1 \xrightarrow{e} T \to 0.
		\]
		Splicing them yields
		\[
		0 \to F \to E \to E_1 \xrightarrow{e} T \to 0.
		\]
		By the Yoneda product formula, $\theta^2_{\A;T,F}$ sends the class
		of this sequence to $(\Sigma h)\partial=g$. This proves \condref{P}.
	\end{proof}

	\subsection{Exact equivalence between $\Sigma \F*\T$ and $\F[1]*\T$}
	
	Let $\HH=\F[1]*\T\subseteq\Db(\A)$. By Happel, Reiten and Smal{\o}
	\cite[Proposition~I.2.1]{HRS}, $\HH$ is the heart of the bounded
	$t$-structure obtained by tilting the standard $t$-structure on
	$\Db(\A)$ with respect to $(\T,\F)$.
	In this subsection, under Beilinson filtered enhancement of $\C$, we will construct an exact equivalence between $\B$ and $\HH$, which can be extended to a derived equivalence between $D^b(\B)$ and $D^b(\HH)$.

	For the proper abelian subcategory $\A$, the hypothesis $E_4$ implies $E_2$,
	so \paperref{Definition}{def:window-realization} and Theorem~\ref{thm:local} give the local realization functor $R_1: D^b(\A)^{[-1, 0]}\to \DW{1}{\A}$. Note that $\HH=\F[1]*\T\subseteq D^b(\A)^{[-1, 0]}$ and $\B=\Sigma\F*\T\subseteq\DW{1}{\A}$. The following result constructs the exact equivalence
	$\HH\xrightarrow{\sim}\B$ by restricting $R_1$ to $\HH$ under \condref{P}. 
	\begin{theorem}\label{thm:K}
		Assume that $\A$ is essentially small. The restriction
		$K=R_1|_{\HH}\colon\HH\to\B$ is exact and fully faithful.
		It is an equivalence if and only if \condref{P} holds.
	\end{theorem}
	
	\begin{proof}
		Firstly, we prove that $K$ takes values in $\B$. For any complex $X\in\HH=\F[1]*\T$, suppose that there is a triangle
		$$
		F[1]\longrightarrow X\longrightarrow T
		\longrightarrow F[2]
		$$
		where $F\in \F$ and $T\in \T$. Applying $R_1$, by Theorem~\ref{thm:local}(1), we obtain the following triangle in $\C$.
		$$
		\Sigma F\longrightarrow R_1X\longrightarrow T
		\longrightarrow\Sigma^2F.
		$$
		Hence $KX=R_1X\in \Sigma \F*\T=\B$.
		
		Next, we prove that $K$ is exact. Suppose
		$$
		0\longrightarrow X\xrightarrow{u}Y\xrightarrow{v}Z\longrightarrow0
		$$
		is a short exact sequence in $\HH$. Since $\HH$ is a heart in $D^b(\A)$, it gives a triangle
		$$
		X\xrightarrow{u}Y\xrightarrow{v}Z\longrightarrow X[1].
		$$
		Applying $R_1$, by Theorem~\ref{thm:local}(1), we obtain a triangle 
		$$
		R_1X\xrightarrow{R_1u}R_1Y\xrightarrow{R_1v}R_1Z\longrightarrow\Sigma R_1X,
		$$
		where $R_1X, R_1Y, R_1Z\in \B$. Since $\B$ is proper abelian, there is a short exact sequence in $\B$.
		$$
		0\longrightarrow R_1X\xrightarrow{R_1u}R_1Y\xrightarrow{R_1v}R_1Z\longrightarrow 0
		$$
		$K$ being fully faithful follows from Remark~\ref{l=1}.
		
		Finally we prove that $K$ is an equivalence if and only if \condref{P} holds.
		
		If \condref{P} holds, it suffices to prove $K$ is dense.  For any object $B\in\B=\Sigma\F*\T$, there is a triangle $\Sigma F\to B\to T\xrightarrow{\delta} \Sigma^2F$, where $F\in\F$ and $T\in \T$. Since \condref{P} holds, there is a $2$-extension
		$$0\to F\to A_1\xrightarrow{f} A_2\to T\to 0$$
		in $\Ext^2_{\A}(T, F)$. Split this $2$-extension into two short exact sequences. The corresponding triangles in $\Db(\A)$ are $F\to A_1\to \mathrm{Im}f\xrightarrow{u} F[1]$ and $\mathrm{Im}f\to A_2\to T\xrightarrow{v} \mathrm{Im}f[1]$. Complete $u[1]\circ v$ into a triangle
		$$
		F[1]\longrightarrow X\longrightarrow T
		\xrightarrow{\,u[1]\circ v\,}F[2].
		$$
		Then $X\in \F[1]*\T=\HH$. Applying $R_1$ to this triangle, by Theorem~\ref{thm:local}(1), we obtain $B\cong K(X)$ as desired.
		
		Conversely, suppose that $K$ is an equivalence. For any $T\in\T, F\in\F$ and $\delta: T\to \Sigma^2F$, complete $\delta$ into a triangle.
		$$
		\Sigma F\xrightarrow{i}B\xrightarrow{p}T\xrightarrow{\delta}\Sigma^2F
		$$
		Then $B\in \Sigma\F*\T=\B$. Since $\B$ is proper abelian, there is a short exact sequence 
		$$0\to \Sigma F\xrightarrow{i}B\xrightarrow{p}T\to0.$$
		Since $K$ is an exact equivalence, suppose the corresponding short exact sequence in $\HH$ is 
		$$0\to F[1]\to X\to T\to0,$$
		which implies a triangle $F[1]\to X\to T\to F[2]$ in $D^b(\A)$. Then the canonical isomorphism $\Ext^2_{\A}(T, F)\to \Hom_{D^b(\A)}(T, F[2])$ gives what we desired.
	\end{proof}
	
	\subsection{Derived equivalence $\Db(\B)\longrightarrow\Db(\A)$}
	If $\A$ is essentially small and \condref{P} holds, choose an exact quasi-inverse
	of the equivalence $K$ in \paperref{Theorem}{thm:K} and set
	\begin{equation}\label{eq:G}
		G=\rho_\HH\circ\Db(K^{-1}):\Db(\B)\longrightarrow\Db(\A).
	\end{equation}
	Here $\rho_\HH:\Db(\HH)\to\Db(\A)$ is the realization functor of the HRS heart in the algebraic
	triangulated category $\Db(\A)$ \cite[Section 2.2]{CHZ}. 
	
	Following \cite[Section 2.1]{HanHe}, we call the torsion pair $(\T,\F)$ \emph{effaceable} if every $a\in\A$ admits an exact sequence
	\begin{equation}\label{eq:sixterm}
		0\longrightarrow F^0\longrightarrow F^1\longrightarrow a
		\longrightarrow T^0\longrightarrow T^1\longrightarrow0,
	\end{equation}
	with $F^i\in\F$ and $T^i\in\T$ for $i=0,1$ such that the corresponding class in $\Ext^3_\A(T^1,F^0)$ vanishes.
	
	We now prove Theorem~\mainthmref{B}.
	\begin{theorem}\label{thm:derived}
		Assume that $\A$ is essentially small and that \condref{P} holds.
		For the triangle functor $G=\rho_\HH\circ\Db(K^{-1}):\Db(\B)\longrightarrow\Db(\A)$, the following are equivalent.
		\begin{enumerate}
			\item $G$ is a triangle equivalence;
			\item $\A$ is contained in the essential image of $G$;
			\item $(\mathcal T,\mathcal F)$ is an effaceable torsion pair;
			\item Every $F\to\Sigma T$, for $F\in\F,T\in\T$, factors
			through an object of $\B$;
			\item Condition \condref{Q} holds;
			\item $\A\subseteq\Sigma^{-1}\B*\B$.
		\end{enumerate}
	\end{theorem}
	\begin{proof}
		By Theorem~\ref{thm:K}, $G$ is an equivalence if and only if $\rho_\HH$ is.
		The equivalences $(1)\Leftrightarrow(2)$ and $(2)\Leftrightarrow(3)$ follow from
		\cite[Proposition~3.3(1),(2)]{CHZ} and \cite[Proposition~3.2(3),(4)]{CHZ}, respectively.
		For $F\in\F$ and $T\in\T$, the full faithfulness of $R_1$ gives a natural isomorphism
		$$
		\Hom_{\Db(\A)}(F,T[1])\xrightarrow{\ \sim\ }\Hom_{\C}(F,\Sigma T).
		$$
		By this isomorphism and Theorem~\ref{thm:K}, the equivalence
		$(1)\Leftrightarrow(4)$ follows from \cite[Propositions~3.1(1),(3) and~3.3(1),(3)]{CHZ}. The equivalence $(5)\Leftrightarrow(6)$ follows from Proposition~\ref{prop:geometric}.
		
		It suffices to prove the equivalence $(4)\Leftrightarrow(5)$.
		
		Assume that $(5)$ holds. For any morphism $\delta: F\to\Sigma T$ with $F\in\F,T\in\T$, suppose the $2$-extension corresponding to $\Sigma\delta$ is $0\to T\to B_1\xrightarrow{f} B_2\to \Sigma F\to 0$. By Yoneda product $\Sigma\delta$ is the composite $\Sigma F\to \Sigma\mathrm{Im}f\to\Sigma^2T$ with $\mathrm{Im}f\in\B$, which implies $(4)$.
		
		Conversely, given $\Sigma h:\Sigma F\to\Sigma^2T$ with $F\in\F,T\in\T$. Suppose that $h$ is the composite $F\xrightarrow{u} B \xrightarrow{v}\Sigma T$. Complete $\Sigma u$ and $v$ into the following triangles, respectively.
		$$B\to B_1\to \Sigma F\xrightarrow{\Sigma u}\Sigma B\qquad T\to B_2\to B\xrightarrow{v}\Sigma T$$
		Since $\B$ is extension-closed, $B_1$ and $B_2$ both lie in $\B$. By \cite[Theorem~2.1(a),(b)]{Dyer}, these triangles give short exact sequences in $\B$ with connecting morphisms $\Sigma u$ and $v$, respectively.
		Splicing these sequences gives a $2$-extension in $\Ext_{\B}^2(\Sigma F, T)$. Thus $(5)$ holds.
	\end{proof}
	
	\section{Comparison before and after tilting}\label{sec:tilted-windows}
	In this section, we study how J{\o}rgensen tilting affects homology and local realization.

	Assume that $\C$ is a Krull--Schmidt triangulated category. Let $\A$ be an extension-closed proper abelian subcategory of $\C$ satisfying $E_4$, and fix a torsion pair $(\T,\F)$ in $\A$. Then $\B=\Sigma\F*\T$ is an extension-closed proper abelian
	subcategory of $\C$ satisfying $E_3$, and $(\Sigma\F,\T)$ is a torsion
	pair in $\B$ \cite[Theorem~B, Lemma~4.3(iv) and Remark~6.1]{Jorgensen}.
	
	We first relate the homology functors $H_i^\A$ and $H_i^\B$ induced by the proper abelian subcategories $\A$ and $\B$, respectively.
	
	\subsection{Homology under tilting}\label{sec:homology}
	For each $X\in\A$, write its functorial torsion decomposition as
	\begin{equation}\label{eq:torsion}
		0\longrightarrow t(X)\xrightarrow{\iota_X}X
		\xrightarrow{\pi_X}f(X)\longrightarrow0.
	\end{equation}
	
	\begin{lemma}\label{lem:basicwindows}
		There are inclusions
		\[
		\A\subseteq\B*\Sigma^{-1}\B,\qquad
		\DW1\A\subseteq\Sigma\B*\B*\Sigma^{-1}\B.
		\]
		For $X\in\A$, there are natural isomorphisms
		\[
		H_1^\B(\Sigma X)\cong t(X),\qquad
		H_0^\B(\Sigma X)\cong\Sigma f(X).
		\]
	\end{lemma}
	\begin{proof}
		The first inclusion follows from \cite[Lemma~4.3(iii)]{Jorgensen}.
		Since $*$ is associative
		and $\B$ is extension closed, we obtain
		\[
		\DW1\A=\Sigma\A*\A
		\subseteq\Sigma\B*\B*\B*\Sigma^{-1}\B
		=\Sigma\B*\B*\Sigma^{-1}\B.
		\]
		
		For $X\in\A$, we have $\Sigma X\in \Sigma\A\subseteq \Sigma\B*\B$. Suspending the triangle associated with \eqref{eq:torsion} gives
		\[
		\Sigma t(X)\xrightarrow{\Sigma\iota_X}\Sigma X
		\xrightarrow{\Sigma\pi_X}\Sigma f(X)\longrightarrow\Sigma^2t(X).
		\]
		$t(X)\in\T\subseteq\B$ and $\Sigma f(X)\in\Sigma\F\subseteq\B$ give
		the last two identifications.
	\end{proof}
	
	\begin{theorem}\label{thm:homology}
		Let $X\in\DW1\A$ and write the
		canonical triangle respect to \cite[Construction 3.5]{WF} as follows.
		\begin{equation}\label{eq:layer}
			\Sigma H_1^\A(X)\longrightarrow X\longrightarrow H_0^\A(X)
			\xrightarrow{\delta_X}\Sigma^2H_1^\A(X)
		\end{equation}
		Then $\Sigma X\in\DW2\B$ and
		\[
		H_2^\B(\Sigma X)\simeq t(H_1^\A(X)),\qquad
		H_0^\B(\Sigma X)\simeq\Sigma f(H_0^\A(X)).
		\]
		There is a short exact sequence in $\B$
		\begin{equation}\label{eq:middle}
			0\longrightarrow\Sigma f(H_1^\A(X))
			\longrightarrow H_1^\B(\Sigma X)
			\longrightarrow t(H_0^\A(X))\longrightarrow0,
		\end{equation}
		which induces the following triangle in $\C$
		\begin{equation}\label{eq:epsilon}
			\Sigma f(H_1^\A(X))
			\longrightarrow H_1^\B(\Sigma X)
			\longrightarrow t(H_0^\A(X))\xrightarrow{\varepsilon_X} \Sigma^2 f(H_1^\A(X)),
		\end{equation}
		where $\varepsilon_X=(\Sigma^2\pi_{H_1^\A(X)})\delta_X\iota_{H_0^\A(X)}$.
	\end{theorem}
	\begin{proof}
		Suspending the triangle \eqref{eq:layer} gives
		$$
		\Sigma^2H_1^\A(X)\longrightarrow\Sigma X\longrightarrow\Sigma H_0^\A(X)
		\longrightarrow\Sigma^3H_1^\A(X)
		$$
		By \paperref{Lemma}{lem:basicwindows}, we have $\Sigma^2H_1^\A(X)\in \Sigma^2\A\subseteq\Sigma^2\B*\Sigma\B\subseteq\DW2\B, \Sigma X\in \DW2\B, \Sigma H_0^{\A}(X)\in \Sigma\A\subseteq\DW2\B$ . Since $H_2^\B(\Sigma H_0^\A(X))=0=H_0^\B(\Sigma^2H_1^\A(X))$, applying \cite[Theorem 4.1]{WF} and Lemma \ref{lem:basicwindows} we obtain
		\begin{align*}
			H_2^\B(\Sigma X)&\simeq H_2^\B(\Sigma^2H_1^\A(X))\simeq t(H_1^\A(X)),\\
			H_0^\B(\Sigma X)&\simeq H_0^\B(\Sigma H_0^\A(X))\simeq\Sigma f(H_0^\A(X)).
		\end{align*}
		The middle part of the long exact sequence is
		\[
		0\to H_1^\B(\Sigma^2H_1^\A(X))\to H_1^\B(\Sigma X)
		\to H_1^\B(\Sigma H_0^\A(X))\to0.
		\]
		\paperref{Lemma}{lem:basicwindows} identifies it with \eqref{eq:middle}.

		Form a homotopy pullback of \eqref{eq:layer} along
		$\iota_{H_0^\A(X)}$, followed by a homotopy pushout along
		$\Sigma\pi_{H_1^\A(X)}$. We obtain morphisms of triangles
		\begin{equation}\label{eq:base-change}
			\begin{tikzcd}[column sep=1.5em,row sep=3em]
				\Sigma H_1^\A(X)\arrow[r]\arrow[d,equal]
				&Z\arrow[r]\arrow[d]
				&t(H_0^\A(X))\arrow[r,"\delta_X\iota_{H_0^\A(X)}"]\arrow[d,"\iota_{H_0^\A(X)}"]
				&\Sigma^2H_1^\A(X)\arrow[d,equal]\\
				\Sigma H_1^\A(X)\arrow[r]&X\arrow[r]&H_0^\A(X)\arrow[r,"\delta_X"']&\Sigma^2H_1^\A(X)
			\end{tikzcd}
		\end{equation}
		and
		\begin{equation}\label{eq:base-change2}
			\begin{tikzcd}[column sep=1.5em,row sep=3em]
				\Sigma H_1^\A(X)\arrow[r]\arrow[d,"\Sigma\pi_{H_1^\A(X)}"']
				&Z\arrow[r]\arrow[d]
				&t(H_0^\A(X))\arrow[r,"\delta_X\iota_{H_0^\A(X)}"]\arrow[d,equal]
				&\Sigma^2H_1^\A(X)\arrow[d,"\Sigma^2\pi_{H_1^\A(X)}"]\\
				\Sigma f(H_1^\A(X))\arrow[r]&B\arrow[r]&t(H_0^\A(X))\arrow[r,"\varepsilon_X"']
				&\Sigma^2f(H_1^\A(X)).
			\end{tikzcd}
		\end{equation}
		
		The octahedral axiom gives triangles
		\[
		\begin{gathered}
			Z\longrightarrow X\longrightarrow f(H_0^\A(X))\longrightarrow\Sigma Z,\\
			\Sigma t(H_1^\A(X))\longrightarrow Z\longrightarrow B
			\longrightarrow\Sigma^2t(H_1^\A(X)).
		\end{gathered}
		\]
		Here $\Sigma t(H_1^\A(X))\in\Sigma\B$, $B\in\B$ and
		$f(H_0^\A(X))\in\Sigma^{-1}\B$. Since $X\in\DW1\A\subseteq\Sigma\B*\B*\Sigma^{-1}\B$,
		we have $B\cong H_1^\B(\Sigma X)$ and the last square of \eqref{eq:base-change2} gives $\varepsilon_X=(\Sigma^2\pi_{H_1^\A(X)})\delta_X\iota_{H_0^\A(X)}$.
	\end{proof}
	
	\begin{corollary}\label{cor:membership}
		For $X\in\DW1\A$,
		\[
		X\in\B\quad\Longleftrightarrow\quad
		H_1^\A(X)\in\F\ \text{and}\ H_0^\A(X)\in\T.
		\]
	\end{corollary}
	\begin{proof}
		If $X\in\B=\Sigma\F*\T$, take a triangle $\Sigma F\to X\to T\to
		\Sigma^2F$ with $F\in\F$ and $T\in\T$. Then $H_1^\A(X)\cong F$ and
		$H_0^\A(X)\cong T$. Conversely, if the two homology objects
		belong to the indicated classes, \eqref{eq:layer} gives
		$X\in\Sigma\F*\T$.
	\end{proof}
	
	\subsection{Local realization functors before and after tilting}
	By relating the local realization functors to the derived equivalence induced by tilting, we characterize when a local realization equivalence for $\A$ passes to its J{\o}rgensen tilt $\B$.
	
	Assume in addition that $\A$ is essentially small satisfying $E_{\max\{4,\ell+2\}}$ for some integer $\ell\geq 1$. Fix a Beilinson filtered enhancement of $\C$. Then $\B$ satisfies $E_{\ell+1}$ by \cite[Theorem~B]{Jorgensen}. Thus \paperref{Theorem}{thm:local} gives the local realization functors
	$$
	R_{\A,\ell+1}:\Db(\A)^{[-\ell-1,0]}\to\DW{\ell+1}{\A},
	\qquad R_{\B,\ell}:\Db(\B)^{[-\ell,0]}\to\DW{\ell}{\B}.
	$$
	Assuming that $R_{\A, \ell+1}$ is an equivalence, we characterize when $R_{\B,\ell}$ is also an equivalence in the following result.
	\begin{proposition}
		\label{prop:prop46}
		Assume that $R_{\A,\ell+1}$ is an equivalence. Then $R_{\B,\ell}$ is an
		equivalence if and only if condition \condref{Q} holds, i.e.,
		$\theta^2_{\B;\Sigma F,T}$ is surjective for every $F\in\F$ and $T\in\T$.
	\end{proposition}
	\begin{proof}
		\(\boldsymbol{(\Rightarrow)}\).
		It follows from \paperref{Theorem}{thm:thresholds}.
		
		\smallskip\noindent\(\boldsymbol{(\Leftarrow)}\).
		By Theorem~\ref{thm:thresholds}, we need to show$$
		\theta^n_{\mathcal B;B,B'}\colon
		\operatorname{Ext}^n_{\mathcal B}(B,B')
		\longrightarrow \operatorname{Hom}_{\mathcal C}(B,\Sigma^nB')
		$$
		is surjective for all $B, B'\in\B$ and $2\leq n\leq \ell+1$.
		
		Since $R_{\A,\ell+1}$ is an equivalence, we have $\theta^n_{\A;A, A'}: \Ext_{\A}^n(A, A')\to \Hom_{\C}(A, \Sigma^n A')$ is surjective for all $A, A'\in \A$ and $2\leq n\leq \ell+2$ by Theorem~\ref{thm:thresholds}. In particular, condition \condref{P} holds. Applying Theorem~\ref{thm:derived}, we have triangle equivalences 
		$$D^b(\B)\xrightarrow{D^b(K^{-1})} D^b(\HH)\xrightarrow{\rho_{\HH}} D^b(\A),$$
		which implies there is the following isomorphisms.
		$$\Ext^n_{\HH}(X, Y)\xrightarrow{\cong} \Hom_{D^b(\HH)}(X, Y[n])\xrightarrow{\cong} \Hom_{D^b(\A)}(X, Y[n])$$
		for all $X, Y\in\HH$ and $n\geq 1$.
		By Theorem~\ref{thm:K} we obtain an exact equivalence $K=R_{\ell+1}|_{\HH}: \HH\to \B$. Then there is an isomorphism for all $X, Y\in\HH$ and $n\geq 1$.
		$$K_*: \Ext^n_{\HH}(X, Y)\longrightarrow \Ext^n_{\B}(KX, KY).$$
		For any $X, Y\in\HH=\F[1]*\T$, consider the triangle $X^{-1}\to X^{0}\to X\to X^{-1}[1]$ in $D^b(\A)$. Applying $\Hom_{D^b(\A)}(-, Y[n])$, we obtain the following commutative diagram with exact rows.
		\[\begin{tikzcd}[column sep=1em]
			{\Hom(X^{-1}, Y[n-1])} & {\Hom(X, Y[n])} & {\Hom(X^0, Y[n])} & {\Hom(X^{-1}, Y[n])} \\
			{\Hom_{\C}(X^{-1}, \Sigma^{n-1}KY)} & {\Hom_{\C}(KX, \Sigma^{n}KY)} & {\Hom_{\C}(X^0, \Sigma^{n}KY)} & {\Hom_{\C}(X^{-1}, \Sigma^nKY)}
			\arrow[from=1-1, to=1-2]
			\arrow[from=1-1, to=2-1]
			\arrow[from=1-2, to=1-3]
			\arrow[from=1-2, to=2-2]
			\arrow[from=1-3, to=1-4]
			\arrow[from=1-3, to=2-3]
			\arrow[from=1-4, to=2-4]
			\arrow[from=2-1, to=2-2]
			\arrow[from=2-2, to=2-3]
			\arrow[from=2-3, to=2-4]
		\end{tikzcd}\]
		The first vertical map is an isomorphism since $X^{-1}$ and $Y[n-1]$ both lie in $D^b(\A)^{[-\ell-1, 0]}$. Then $R_{\A, \ell+1}$ being an equivalence gives this isomorphism.  By Theorem~\ref{thm:thresholds}, we have $\theta^j_{\A}$ is surjective for $2\leq j\leq \ell+2$. Then applying Lemma~\ref{lem:window-boundaries} for $X^0\in\A$ and $Y[n-1]\in D^b(\A)^{[-\ell-1, 0]}$ gives the third vertical map is surjective. 
		The fourth vertical map is the comparison $\Psi_1$ for $X^{-1}$ and $Y[n-1]$, so it is injective by \eqref{eq:window-comparisons} in the proof of Theorem~\ref{thm:thresholds}. Hence by the Four Lemma the second vertical map $\Hom_{D^b(\A)}(X, Y[n])\to \Hom_{ \C}(KX, \Sigma^n KY)$ is surjective.
		The following commutative diagram shows that $\Ext^n_{\B}(KX, KY)\to\Hom_{\C}(KX,\Sigma^nKY)$ is surjective for any $X, Y\in\HH$ and $2\leq n\leq \ell+1$.
		\[\begin{tikzcd}
			{\Ext^n_{\HH}(X, Y)} & {\Hom_{D^b(\A)}(X, Y[n])} \\
			{\Ext^n_{\B}(KX, KY)} & {\Hom_{\C}(KX,\Sigma^nKY)}
			\arrow["\sim", from=1-1, to=1-2]
			\arrow["{K_*}", from=1-1, to=2-1]
			\arrow[from=1-2, to=2-2]
			\arrow[from=2-1, to=2-2]
		\end{tikzcd}\]
		Since $K$ is dense, $
		\theta^n_{\mathcal B;B,B'}\colon
		\operatorname{Ext}^n_{\mathcal B}(B,B')
		\longrightarrow \operatorname{Hom}_{\mathcal C}(B,\Sigma^nB')
		$
		is surjective for all $B, B'\in\B$ and $2\leq n\leq \ell+1$.
	\end{proof}
	
	\begin{corollary}\label{cor:square}
		Assume that both $R_{\mathcal A,\ell+1}$ and $R_{\mathcal B,\ell}$ are equivalences.
		Then $G=\rho_{\HH}\circ D^b(K^{-1})$ in \eqref{eq:G} is a triangle equivalence. Its restriction
		$\Phi_\ell:\Db(\B)^{[-\ell,0]}\to\Db(\A)^{[-\ell-1,0]}$ makes the following diagram commute up to isomorphism
		on each object.
		\begin{equation}\label{eq:window-square}
			\begin{tikzcd}[column sep=large,row sep=large]
				\Db(\B)^{[-\ell,0]}\arrow[r,"\Phi_\ell"]
				\arrow[d,"R_{\B,\ell}"',"\sim"]
				&\Db(\A)^{[-\ell-1,0]}\arrow[d,"R_{\A,\ell+1}","\sim"']\\
				\DW{\ell}{\B}\arrow[r,hook,"\iota"']
				&\DW{\ell+1}{\A}.
			\end{tikzcd}
		\end{equation}
		Here $\iota$ is the inclusion.
	\end{corollary}
	\begin{proof}
		The equivalence of $R_{\A,\ell+1}$ implies \condref{P} by
		\paperref{Theorem}{thm:thresholds}. Since $R_{\B,\ell}$ is also an
		equivalence, \paperref{Proposition}{prop:prop46} gives \condref{Q}.
		Let $K=R_{\A,\ell+1}|_\HH$. 
		\paperref{Theorem}{thm:derived} makes
		$G=\rho_\HH\circ \Db(K^{-1})$ a triangle equivalence.
		Since $G(\B)\subseteq\HH\subseteq\Db(\A)^{[-1,0]}$,
		$$
		G\bigl(\Db(\B)^{[-\ell,0]}\bigr)
		=G(\B[\ell]*\cdots*\B)
		\subseteq\HH[\ell]*\cdots*\HH
		\subseteq\Db(\A)^{[-\ell-1,0]}.
		$$
		Thus $\Phi_\ell$ is well defined. $\B\subseteq \Sigma\A*\A$ gives the inclusion $\iota: \DW{\ell}{\B}\hookrightarrow \DW{\ell+1}{\A}$.
		
		For any complex $Z\in\Db(\B)^{[-\ell,0]}$, let $Z$ be in $C(\B)^{[-\ell, 0]}$.
		We will construct isomorphisms
		$$
		\alpha_n:R_{\A,\ell+1}\Phi_\ell(\sigma^{\ge-n}Z)
		\xrightarrow{\sim}R_{\B,\ell}(\sigma^{\ge-n}Z),
		\qquad 0\le n\le\ell,
		$$
		where $\sigma^{\geq -n}$ is the brutal truncation.
		
		For $n=0$, both sides are identified naturally with $Z^0$.
		
		For $n=1$, consider the triangle
		$$
		Z^{-1}\xrightarrow{d_Z^{-1}}Z^0\longrightarrow\sigma^{\ge-1}Z\longrightarrow Z^{-1}[1].
		$$
		Since the restrictions of $R_{\A,\ell+1}\Phi_\ell$ and $R_{\B,\ell}$ to $\B$ are naturally isomorphic to the inclusion $\B\hookrightarrow\C$, the first square commutes and \textup{(TR3)} gives $\alpha_1$.

		Now let $2\le n\le\ell$ and assume that $\alpha_{n-1}$ has been constructed compatibly with $p_{n-1}$.
		Consider the following triangle in $\Db(\B)$.
		$$
		Z^{-n}[n-1]\xrightarrow{d_n}\sigma^{\ge1-n}Z
		\xrightarrow{i_n}\sigma^{\ge-n}Z
		\xrightarrow{p_n}Z^{-n}[n]
		$$
		Applying $R_{\A, \ell+1}\Phi_{\ell}$ and $R_{\B, \ell}$ to this triangle respectively, by Theorem~\ref{thm:local}(1) we
		obtain the following diagram where the top and bottom rows are both triangles in $\C$.
		\[
		\resizebox{.98\linewidth}{!}{\begin{tikzcd}[ampersand replacement=\&,column sep=5.8em,row sep=1.8em]
				\begin{gathered}R_{\A,\ell+1}\Phi_\ell\\(Z^{-n}[n-1])\end{gathered}\arrow[r,"R_{\A,\ell+1}\Phi_\ell(d_n)"]
				\arrow[d,"\cong"]
				\&\begin{gathered}R_{\A,\ell+1}\Phi_\ell\\(\sigma^{\ge1-n}Z)\end{gathered}
				\arrow[r,"R_{\A,\ell+1}\Phi_\ell(i_n)"]\arrow[d,"\alpha_{n-1}"]
				\&\begin{gathered}R_{\A,\ell+1}\Phi_\ell\\(\sigma^{\ge-n}Z)\end{gathered}
				\arrow[r,"R_{\A,\ell+1}\Phi_\ell(p_n)"]\arrow[d,dashed,"\alpha_n"]
				\&\begin{gathered}R_{\A,\ell+1}\Phi_\ell\\(Z^{-n}[n])\end{gathered}\arrow[d,"\cong"]\\
				\begin{gathered}R_{\B,\ell}\\(Z^{-n}[n-1])\end{gathered}\arrow[r,"R_{\B,\ell}(d_n)"']
				\&\begin{gathered}R_{\B,\ell}\\(\sigma^{\ge1-n}Z)\end{gathered}\arrow[r,"R_{\B,\ell}(i_n)"']
				\&\begin{gathered}R_{\B,\ell}\\(\sigma^{\ge-n}Z)\end{gathered}\arrow[r,"R_{\B,\ell}(p_n)"']
				\&\begin{gathered}R_{\B,\ell}\\(Z^{-n}[n])\end{gathered}
		\end{tikzcd}}
		\]
		
		It remains to check the left square. By induction hypothesis, we have 
		$$
		R_{\B,\ell}(p_{n-1})\alpha_{n-1}=R_{\A,\ell+1}\Phi_{\ell}(p_{n-1}):R_{\A,\ell+1}\Phi_{\ell}(\sigma^{\geq 1-n}Z)\to R_{\B,\ell}(Z^{1-n}[n-1]).$$
		Then
		$$
		\begin{aligned}
			R_{\mathcal B,\ell}(p_{n-1})\circ\alpha_{n-1}
			\circ R_{\mathcal A,\ell+1}\Phi_\ell(d_n)
			&=R_{\mathcal A,\ell+1}\Phi_\ell(p_{n-1}\circ d_n)\\
			&=\Sigma^{n-1}(d_Z^{-n})\\
			&=R_{\mathcal B,\ell}(p_{n-1})\circ R_{\mathcal B,\ell}(d_n).
		\end{aligned}
		$$
		By the weak kernel property, we obtain $\alpha_{n-1}\circ R_{\A,\ell+1}\Phi_{\ell}(d_n)=R_{\B,\ell}(d_n)$. The dashed arrow is zero because $\operatorname{Hom}_{D^b(\mathcal B)}
		\bigl(Z^{-n}[n-1],\sigma^{\ge 2-n}Z\bigr)=0$.
		\[
		\resizebox{.98\linewidth}{!}{\begin{tikzcd}[ampersand replacement=\&,column sep=5em,row sep=2.7em]
				\& R_{\A,\ell+1}\Phi_\ell(Z^{-n}[n-1])
				\arrow[dl,dashed]
				\arrow[d,"{\substack{\alpha_{n-1}\circ R_{\A,\ell+1}\Phi_\ell(d_n)\\{}-R_{\B,\ell}(d_n)}}"]\\
				R_{\B,\ell}(\sigma^{\ge2-n}Z)
				\arrow[r,"{R_{\B,\ell}(i_{n-1})}"']
				\& R_{\B,\ell}(\sigma^{\ge1-n}Z)
				\arrow[r,"{R_{\B,\ell}(p_{n-1})}"']
				\& R_{\B,\ell}(Z^{1-n}[n-1])
				\arrow[r,"{-\Sigma R_{\B,\ell}(d_{n-1})}"']
				\& \Sigma R_{\B,\ell}(\sigma^{\ge2-n}Z). 
		\end{tikzcd}}
		\] 
		Thus the left square commutes.
		By induction hypothesis and \textup{(TR3)}, there is an isomorphism $\alpha_n$. The induction follows \cite[Propositions 3.2 and 3.7]{CY}.
	\end{proof}
	
	\section{Examples}\label{sec:examples}
	In this section, we will give some examples for Theorem~\ref{thm:thresholds} and Theorem~\ref{thm:derived}.
	
	\subsection{Two tilts at splitting torsion pairs}
	Let $k$ be a field, and $Q$ be the quiver
	$1\xrightarrow{\alpha}2\xrightarrow{\beta}3$. Suppose that $\Lambda=kQ/(\beta\alpha)$.
	Denote by $\operatorname{mod}\Lambda$ the category of finite-dimensional
	left $\Lambda$-modules.
	For $i=1,2,3$, let $S_i$ be the simple module supported at vertex $i$
	and let $P_i=\Lambda e_i$ be its indecomposable projective modules.
	$$
	\begin{aligned}
		S_1&=(k\to0\to0), & P_1&=(k\xrightarrow{1}k\to0),\\
		S_2&=(0\to k\to0), & P_2&=(0\to k\xrightarrow{1}k),\\
		S_3&=(0\to0\to k), & P_3&=S_3.
	\end{aligned}
	$$
	We have the short exact sequences in $\operatorname{mod}\Lambda$
	$$
	0\longrightarrow S_2\longrightarrow P_1\longrightarrow S_1\longrightarrow0,
	\qquad
	0\longrightarrow S_3\longrightarrow P_2\longrightarrow S_2\longrightarrow0.
	$$
	Then we obtain a projective resolution of $S_1$
	$$0\longrightarrow P_3\longrightarrow P_2\xrightarrow{d} P_1\longrightarrow S_1\longrightarrow 0,$$
	where $d=(0, 1_k, 0)$.
	Hence we have
	$
	\operatorname{Ext}^1_\Lambda(S_1, S_3)=0, \operatorname{Ext}^2_\Lambda(S_1, S_3)\cong k$, and $\operatorname{Ext}^n_\Lambda(S_3, S_1)=0
	$ for all $n\geq 1$. 
	
	Suppose that $\C=\Db(\operatorname{mod}\Lambda)$. Let $\A=\operatorname{add}(S_1,S_3)\subseteq \C$
	be the full subcategory consisting of finite direct sums of copies of $S_1$
	and $S_3$ up to isomorphism. Thus $\A$ is an extension-closed semisimple abelian subcategory of $\operatorname{mod}\Lambda$, and hence a proper abelian subcategory of $\C$. We mention that the subcategory $\A$ cannot be the heart of a bounded $t$-structure on $\C$ since $\A$ does not generate $\C$, whereas the heart of any bounded $t$-structure does.
	\begin{proposition}
		Keep the notation as above. Then the pairs $(\operatorname{add}(S_1), \operatorname{add}(S_3))$ and $(\operatorname{add}(S_3), \operatorname{add}(S_1))$ are both splitting torsion pairs in $\A$.
	\end{proposition}
	\begin{proof}
		Since $S_1=(k\to 0\to 0)$ and $S_3=(0\to0\to k)$, we have
		$$\Hom_{\A}(\operatorname{add}(S_1), \operatorname{add}(S_3))=0=\Hom_{\A}(\operatorname{add}(S_3), \operatorname{add}(S_1)).$$ 
		For any $M=(V_1\to0\to V_3)\in \A$, we have the following split short exact sequences
		$$
		0\longrightarrow
		\underbrace{(V_1\to0\to0)}_{\in \operatorname{add}(S_1)}
		\longrightarrow M\longrightarrow
		\underbrace{(0\to0\to V_3)}_{\in \operatorname{add}(S_3)}
		\longrightarrow0, 
		$$ and 
		$$
		0\longrightarrow
		\underbrace{(0\to0\to V_3)}_{\in \operatorname{add}(S_3)}
		\longrightarrow M\longrightarrow
		\underbrace{(V_1\to0\to0)}_{\in \operatorname{add}(S_1)}
		\longrightarrow0.
		$$
		Then the assertion holds.
	\end{proof}
	
	We now compute the J{\o}rgensen tilt of $\A$ at each of these torsion pairs and compare the results.
	
	\begin{proposition}\label{prop:split-tilt-equivalence}
		Let $\T=\operatorname{add}(S_3)$ and $\F=\operatorname{add}(S_1)$. Then the J{\o}rgensen tilt is $\B=\Sigma \F*\T=\operatorname{add}(\Sigma S_1, S_3)$. The restriction $K = R_1|_\HH$ of Theorem~\ref{thm:K} is an exact equivalence from the HRS heart $\HH=\F[1]*\T$ to $\B$,
		and the functor $G: D^b(\B)\to D^b(\A)$ of Theorem~\ref{thm:derived} is a triangle equivalence.
	\end{proposition}
	\begin{proof}
		For any $B\in\B$, there is a triangle 
		$$
		\Sigma F\longrightarrow B\longrightarrow T
		\xrightarrow{\delta}\Sigma^2F,
		$$
		where $F\in \operatorname{add}(S_1)$ and $T\in \operatorname{add}(S_3)$. Since $T$ is a projective $\Lambda$-module, we have
		$$
		\delta\in \operatorname{Hom}_{\mathcal C}(T,\Sigma^2F)
		\cong \operatorname{Ext}^2_\Lambda(T,F)=0.$$
		Then $B\cong \Sigma F\oplus T$ and $\mathcal B\subseteq\operatorname{add}(\Sigma S_1,S_3)$. Conversely, for any $F\in \operatorname{add}(S_1)$ and $T\in \operatorname{add}(S_3)$, there is a split triangle
		$$
		\Sigma F\longrightarrow\Sigma F\oplus T
		\longrightarrow T\xrightarrow{0}\Sigma^2F.
		$$
		Hence $\Sigma \F*\T= \operatorname{add}(\Sigma S_1, S_3)$.
		
		\condref{P} holds since $\Hom_{ \C}(T, \Sigma^2 F)=0$ for all $T\in \T$ and $F\in \F$. Then by Theorem~\ref{thm:K}, $K=R_1|_\HH$ is an exact equivalence. $\Hom_{ \C}(\Sigma F, \Sigma^2 T)\cong \Ext^1_\Lambda(F, T)=0$ yields condition \condref{Q}. Hence $G=\rho_\HH\circ\Db(K^{-1}):\Db(\B)\longrightarrow\Db(\A)$ is a triangle equivalence by Theorem~\ref{thm:derived}.
	\end{proof}
	\begin{proposition}\label{prop:split-tilt-obstruction}
		Suppose that $\T=\operatorname{add}(S_1)$ and $\F=\operatorname{add}(S_3)$.
		Let $E$ be the complex $P_2\xrightarrow{d} P_1$ concentrated in degrees $-1$ and $0$. Then the Jørgensen tilt is $\B=\Sigma\F*\T= \operatorname{add}(\Sigma S_3, E, S_1)$.  The restriction $K = R_1|_\HH$ of Theorem~\ref{thm:K} is not dense. Moreover, $D^b(\B)$ and $D^b(\A)$ are not triangle equivalent.
	\end{proposition}
	\begin{proof}
		The projective resolution $0\longrightarrow P_3\longrightarrow P_2\xrightarrow{d} P_1\longrightarrow S_1\longrightarrow 0$ gives $\mathrm{Ker} d=S_3$ and $\mathrm{Coker} d=S_1$. Hence the standard truncation triangle of $E$ in $\C$ is 
		\begin{equation}\label{eq:E-truncation}
			\Sigma S_3\longrightarrow E\longrightarrow S_1
			\xrightarrow{\delta}\Sigma^2S_3.
		\end{equation}
		We first show that $\delta\neq 0$. Since $E$ is the cone of $d:P_2\to P_1$, applying $\operatorname{Hom}_{\C}(-,\Sigma S_3)$ to the triangle $P_2\xrightarrow{d} P_1\to E\to \Sigma P_2$ gives an exact sequence
		$$
		\Hom_{\C}(\Sigma P_2,\Sigma S_3)
		\longrightarrow \Hom_{\C}(E,\Sigma S_3)
		\longrightarrow \Hom_{\C}(P_1,\Sigma S_3).
		$$
		$\Hom_{\C}(\Sigma P_2,\Sigma S_3)\cong \Hom_{\Lambda}(P_2, S_3)=0$ and $\Hom_{ \C}(P_1, \Sigma S_3)=\Ext^1_{\Lambda}(P_1, S_3)=0$ since $P_1$ is projective. Then $\Hom_{ \C}(E, \Sigma S_3)=0$.
		If $\delta=0$, triangle~\eqref{eq:E-truncation} would split. Its first map would then admit a nonzero retraction $E\to\Sigma S_3$, contradicting this vanishing. Hence $\delta\ne0$.
		
		As $\Ext^2_\Lambda(S_1,S_3)\cong k$, it follows that $\Hom_{\C}(S_1,\Sigma^2S_3)=k\delta$. For any $B\in \B=\Sigma \F*\T$, there is a triangle
		$$
		(\Sigma S_3)^{\oplus b}\longrightarrow B\longrightarrow
		S_1^{\oplus a}\xrightarrow{w}(\Sigma^2S_3)^{\oplus b},
		$$
		for some $a,b\geq 0$. We can express $w$ as a direct sum of copies of $\delta$, $S_1\to0$, and $0\to\Sigma^2S_3$. Hence $B\in\operatorname{add}(\Sigma S_3,E,S_1)$. Conversely, $\operatorname{add}(\Sigma S_3,E,S_1)\subseteq \Sigma\F*\T$ follows from the fact that $\Sigma S_3,E,S_1$ belong to $\B$ and $\B$ is closed under finite direct sums, direct summands and extensions. Hence $\B=\Sigma\F*\T= \operatorname{add}(\Sigma S_3, E, S_1)$.
		
		Since $\A$ is semisimple, $\Ext_{\A}^2(T, F)=0$ for all $T\in\T$ and $F\in\F$. But $\Hom_{ \C}(S_1, \Sigma^2 S_3)\cong \Ext^2_{\Lambda}(S_1, S_3)\cong k$. Then the nonzero morphism $\delta$ in  \eqref{eq:E-truncation} shows that \condref{P} fails. Hence $K = R_1|_\HH$ is not dense by Theorem~\ref{thm:K}.
		
		Finally we show that there is no triangle equivalence $D^b(\B)\to D^b(\A)$. Since $\B$ is proper abelian, triangle~\eqref{eq:E-truncation} gives a nonsplit short exact sequence $0\to \Sigma S_3\to E\to S_1\to 0$ in $\B$. Then there is a triangle in $D^b(\B)$
		$$
		\Sigma S_3\longrightarrow E
		\longrightarrow S_1\xrightarrow{\mu}(\Sigma S_3)[1],
		$$
		where $\mu$ is nonzero. $S_1$ and $(\Sigma S_3)[1]$ are indecomposable, since their endomorphism rings are $k$. They are nonisomorphic, since their cohomology in $D^b(\B)$ is concentrated in degrees $0$ and $-1$, respectively. But every nonzero morphism between indecomposable objects of $D^b(\A)$ is an isomorphism since $\A$ is semisimple. Hence there is no triangle equivalence $D^b(\B)\to D^b(\A)$.
	\end{proof}
	\subsection{Nonsplitting torsion pairs in a nonalgebraic triangulated category}\label{sec:spectra-example}
	
	Let $\SH$ denote the stable homotopy category of spectra, with suspension $\Sigma$ and sphere spectrum $\mathbb S$.
	For a spectrum $X$ and an integer $i$, its $i$th stable homotopy group is
	$\pi_i(X)=\Hom_{\mathrm{SH}}(\Sigma^i\mathbb S,X)$.
	Let $\C$ be the full subcategory of $\mathrm{SH}$ consisting of spectra $X$ for which each $\pi_i(X)$ is finite and $\pi_i(X)=0$ for all but finitely many $i$.
	
	For an abelian group $M$, let $HM$ denote the Eilenberg--Mac Lane spectrum with $\pi_0(HM)=M$ and all other homotopy groups zero \cite[\S2.1, p.~6]{Hatcher}.
	Let $\mathcal P$ be the full subcategory of $\C$ consisting, up to isomorphism, of the spectra $HM$ for finite abelian $5$-groups $M$. Set
	$$
	\A=\Sigma^7\mathcal P*\mathcal P.
	$$
	Thus $\A$ consists precisely of the spectra $X$ whose homotopy groups are finite $5$-groups and vanish outside degrees $0$ and $7$. For any object $X\in \A$, the canonical $t$-structure on $\SH$ gives a triangle in $\C$
	$$
	\Sigma^7 H\pi_7(X)\longrightarrow X\longrightarrow H\pi_0(X)
	\longrightarrow\Sigma^8 H\pi_7(X).
	$$
	
	\begin{lemma}\label{lem:finite-homotopy-ambient}
		\begin{enumerate}[label=\textup{(\arabic*)}]
			\item The category $\C$ is a nonalgebraic Krull--Schmidt triangulated category admitting a Beilinson filtered enhancement.
			\item The subcategory $\A$ is an essentially small extension-closed proper abelian subcategory of $\C$. It satisfies $E_5$ and fails $E_6$. In particular, $\A$ is not the heart of any $t$-structure on $\C$.
		\end{enumerate}
	\end{lemma}
	
	\begin{proof}
		(1) For any triangle $X\to Y\to Z\to \Sigma X$ in $\SH$ with $X, Y\in\C$, there is an exact sequence $\pi_i(Y)\to \pi_i(Z)\to \pi_{i-1}(X)$. Since $\pi_i(Y)$ and $\pi_{i-1}(X)$ are both finite groups, so is $\pi_i(Z)$. Then $Z\in\C$. Since $\C$ is also closed under shifts and direct summands, it is a thick subcategory of $\SH$. Modoi's filtered enhancement of $\SH$ \cite[Theorem~7]{Modoi} therefore restricts to $\C$ by \cite[Proposition~5.4]{Lorenzin}.
		
		For the Krull--Schmidt property, it remains to prove that $\C$ has split idempotents and the endomorphism ring of every object is semi-perfect \cite[Corollary~4.4]{Krause}.
		Since $\SH$ admits countable coproducts, its idempotents split by \cite[Proposition~1.6.8]{Neeman}, and hence so do those of its thick subcategory $\C$. Let $0\ne X\in\C$ and let $b$ be the largest integer such that $\pi_b(X)\ne0$.
		Since $X$ is bounded below and each $\pi_i(X)$ is finite, it admits a bounded-below CW model of finite type by \cite[Chapter~II, Proposition~4.26(ii)]{Rudyak}.
		Its $(b+1)$-skeleton $K$ is therefore a finite spectrum. Complete the inclusion to a triangle $K\to X\to Q\to\Sigma K$ in $\SH$.
		All cells of $Q$ have degree at least $b+2$, while $\pi_i(X)=0$ for $i>b$.
		The orthogonality gives $\Hom_{\SH}(Q,X)=0=\Hom_{\SH}(\Sigma^{-1}Q,X)$.
		Applying $\Hom_{\SH}(-,X)$ to the triangle gives an isomorphism of abelian groups
		$\operatorname{End}_{\C}(X)\cong\Hom_{\SH}(K,X).$
		$\Hom_{\SH}(K,X)$ is the degree-zero cohomology of $K$ represented by $X$. It is finite by \cite[Chapter~II, Proposition~4.25(ii)]{Rudyak}, since $K$ is finite and all the homotopy groups of $X$ are finite.
		Hence $\operatorname{End}_{\C}(X)$ is a finite ring and therefore semiperfect. Then $\C$ is Krull--Schmidt.
		
		Suppose that $\C$ is algebraic. For any $Y\in\C$, complete $2\,\mathrm{id}_Y$ to a triangle
		$$
		Y \xrightarrow{\,2\,\mathrm{id}_Y\,} Y \longrightarrow Y/2 \longrightarrow \Sigma Y.
		$$
		By \cite[Proposition~1]{Schwede}, we have $2\,\mathrm{id}_{Y/2}=0$.

		Consider the mod-$2$ Moore spectrum $M=\mathbb S/2$ and set $X=\tau_{\leq1}M$. Then $X$ belongs to $\C$, since $X$ has nonzero homotopy groups only in degrees $0$ and $1$, which are both isomorphic to $\mathbb Z/2$. Complete $2\,\mathrm{id}_X$ to a triangle in $\C$
		$$
		X\xrightarrow{\,2\,\mathrm{id}_X\,}X
		\longrightarrow X/2\longrightarrow\Sigma X.
		$$
		Mapping the cofiber sequence $\mathbb S\xrightarrow{2}\mathbb S\to M$ into $X$, we obtain that the mapping spectrum from $M$ to $X$ is equivalent to $\Sigma^{-1}(X/2)$. $M\to X$ induces an isomorphism on maps out of $M$, since $M$ has cells only in degrees $0$ and $1$ and truncation preserves homotopy in these degrees. We obtain
		$$
		\pi_1(X/2)\cong\Hom_{\mathrm{SH}}(M,X)
		\cong\operatorname{End}_{\mathrm{SH}}(M)\cong\mathbb Z/4
		$$
		by the Moore spectrum calculation in \cite[proof of Proposition~5]{Schwede}. Since multiplication by $2$ on $\mathbb Z/4$ is nonzero, $2\,\mathrm{id}_{X/2}\ne0$ in $\C$.
		This contradiction proves that $\C$ is nonalgebraic.
		
		(2) Since the isomorphism classes of finite abelian $5$-groups form a set, $\A$ is essentially small.
		The long exact sequence of homotopy groups shows that $\A$ is extension-closed in $\C$.
		By \cite[Theorem~D]{Jorgensen}, to prove that the additive subcategory $\A$ is proper abelian, it suffices to show that $\A$ satisfies $E_2$ and that $\A*\Sigma\A\subseteq\Sigma\A*\A$.
		
		Indeed, $\A$ satisfies $E_5$.
		The graded group $\Hom_{\SH}(H(\mathbb Z/5),\Sigma^*H(\mathbb Z/5))$ is the mod-$5$ Steenrod algebra \cite[Theorem~10.50]{Cohen}.
		Its Bockstein $\beta$ has degree one and satisfies $\beta^2=0$, and its reduced powers $P^r$ have degree $8r$ for $r\ge1$. Hence its components in degrees $2$ through $7$ are all zero.
		Every finite abelian $5$-group has a composition series with factors $\mathbb Z/5$, and the short exact sequences of such a series give triangles of Eilenberg--Mac Lane spectra. The long exact sequences give
		\begin{equation}\label{eq:five-primary-hom-gap}
			\Hom_{\C}(P_1,\Sigma^j P_2)=0
			\qquad(P_1,P_2\in\mathcal P,\ 2\le j\le7).
		\end{equation}
		Fix $1\le i\le5$. Since $\Sigma^i\A=\Sigma^{7+i}\mathcal P*\Sigma^i\mathcal P$ and $\A=\Sigma^7\mathcal P*\mathcal P$, Postnikov orthogonality gives that $\Hom_{\C}(\Sigma^{7+i}\P, \Sigma^7\P), \Hom_{\C}(\Sigma^{7+i}\P, \P)$ and $\Hom_{\C}(\Sigma^{i}\P, \P)$ all vanish. \eqref{eq:five-primary-hom-gap} gives $\Hom_{ \C}(\Sigma^i\P, \Sigma^7\P)=0$. By \cite[Lemma~3.1]{WF}, $\A$ satisfies $E_5$ and hence $E_2$.
		
		As a Serre subcategory of the Postnikov heart, $\P$ is a proper abelian subcategory in $\C$. The following calculation gives the required inclusion.
		$$
		\begin{aligned}
			\A*\Sigma\A
			&=\Sigma^7\P*\P*\Sigma^8\P*\Sigma\P\\
			&\overset{(1)}{\subseteq}\Sigma^7\P*\Sigma^8\P*\P*\Sigma\P\\
			&\overset{(2)}{\subseteq}\Sigma^8\P*\Sigma^7\P*\Sigma\P*\P\\
			&\overset{(3)}{\subseteq}\Sigma^8\P*\Sigma\P*\Sigma^7\P*\P\\
			&=\Sigma\A*\A.
		\end{aligned}
		$$
		\begin{enumerate}[nosep]
			\item \strut $\Hom_{\C}(\Sigma^8\P,\Sigma\P)=0$ by Postnikov orthogonality.
			\item \strut \cite[Lemma~4.1]{Jorgensen}.
			\item \strut $\Hom_{\C}(\Sigma\P,\Sigma^8\P)=0$ by \eqref{eq:five-primary-hom-gap}.
		\end{enumerate}
		Thus $\A$ is a proper abelian subcategory of $\C$.
		
		Finally, we prove that $\A$ fails $E_6$. Consider the nonsplit short exact sequence in the category of finite abelian $5$-groups
		$$
		0\longrightarrow\mathbb Z/5
		\xrightarrow{\overline1\mapsto\overline5}
		\mathbb Z/25
		\longrightarrow\mathbb Z/5
		\longrightarrow0.
		$$
		Since $\P$ is a proper abelian subcategory in $\C$, there is a triangle
		$$
		H(\mathbb Z/5)\longrightarrow
		H(\mathbb Z/25)\longrightarrow
		H(\mathbb Z/5)
		\xrightarrow{\delta}\Sigma H(\mathbb Z/5)
		$$
		with $\delta\neq 0$. Let $X=H(\mathbb Z/5)\in\P\subseteq\A$ and $Y=\Sigma^7H(\mathbb Z/5)\in\Sigma^7\P\subseteq\A$. Since $\delta\neq 0$, we obtain
		$$
		\begin{aligned}
			\operatorname{Hom}_{\C}(\Sigma^6X,Y)
			&=\operatorname{Hom}_{\C}
			\bigl(\Sigma^6H(\mathbb Z/5),
			\Sigma^7H(\mathbb Z/5)\bigr)\\
			&\cong\operatorname{Hom}_{\C}
			\bigl(H(\mathbb Z/5),\Sigma H(\mathbb Z/5)\bigr)\\
			&\neq0.
		\end{aligned}
		$$
		Thus $\A$ fails to satisfy $E_6$.
	\end{proof}
	
	Next, we will verify Theorem A and Theorem B, respectively.
	\begin{proposition}\label{prop:spectra-local}
		For $1\leq\ell\leq4$, the local realization functor
		$R_\ell\colon\Db(\A)^{[-\ell,0]}\to\DW{\ell}{\A}$ is an extriangulated equivalence.
	\end{proposition}
	\begin{proof}
		By Lemma~\ref{lem:finite-homotopy-ambient} and Theorem~\mainthmref{A}, it suffices to prove that $\theta^n_{\A;X,Y}$ is surjective for all $X,Y\in\A$ and $2\le n\le5$.
		We prove this by induction on $n$. $\theta^1_{\A;X,Y}$ is surjective since $\A$ is an extension-closed proper abelian subcategory.
		Fix $2\le n\le5$ and assume surjectivity in degree $n-1$ for all objects $X$ and $Y$ in $\A$.
		By \eqref{eq:five-primary-hom-gap} and Postnikov orthogonality, $\Hom_\C(\Sigma^7\P,\Sigma^nY)=0$.
		Considering the triangle $\Sigma^7H\pi_7(X)\to X\to H\pi_0(X)\to\Sigma^8H\pi_7(X)$, we see that every morphism $X\to\Sigma^nY$ factors through $H\pi_0(X)$.
		Since $\pi_0(X)$ is a finite direct sum of cyclic $5$-groups, naturality and additivity of $\theta^n$ reduce us to $X=H(\mathbb Z/5^r)$ for some $r\ge1$.
		
		For $1\le i\le11$, the $5$-primary part of $\pi_i(\mathbb S)$ vanishes except for $\mathbb Z/5$ in degree $7$ \cite[Table~1]{IWX}.
		The defining triangle of the Moore spectrum $\mathbb S\xrightarrow{5^r}\mathbb S\to\mathbb S/5^r\to\Sigma\mathbb S$ therefore gives
		$\pi_0(\mathbb S/5^r)\cong\mathbb Z/5^r$ and $\pi_7(\mathbb S/5^r)\cong\pi_8(\mathbb S/5^r)\cong\mathbb Z/5$, with no other nonzero groups through degree $11$.
		Thus $\tau_{\le7}(\mathbb S/5^r)\in\A$.
		The reduction $\mathbb S/5^{r+1}\to\mathbb S/5^r$ induced by $(5,1)$ on the spheres gives the quotient on $\pi_0$, an isomorphism on $\pi_7$ and zero on $\pi_8$, since the last two groups are the cokernel and kernel of $5^r$ on $\pi_7(\mathbb S)$, respectively.
		
		Let $w\colon H(\mathbb Z/5^r)\to\Sigma^nY$.
		Since $\Sigma^nY$ is concentrated in degrees $2$ through $12$ and the cone of $\mathbb S/5^r\to\tau_{\le11}(\mathbb S/5^r)$ lies in degrees $\ge13$, Postnikov orthogonality and the Moore triangle give
		$$
		\Hom_{\SH}\bigl(\tau_{\le11}(\mathbb S/5^r),\Sigma^nY\bigr)
		\hookrightarrow\Hom_{\SH}(\mathbb S/5^r,\Sigma^nY)=0.
		$$
		Thus every map $\tau_{\le7}(\mathbb S/5^r)\to\Sigma^nY$ factors through the last arrow of the Postnikov triangle
		$$
		\Sigma^8H(\mathbb Z/5)\longrightarrow\tau_{\le11}(\mathbb S/5^r)
		\longrightarrow\tau_{\le7}(\mathbb S/5^r)\longrightarrow\Sigma^9H(\mathbb Z/5).
		$$
		Since reduction is zero on $\pi_8$, naturality shows that the last arrow vanishes after precomposition with the reduction on $\tau_{\le7}$. Hence $we=0$ for the composite
		$$
		e\colon\tau_{\le7}(\mathbb S/5^{r+1})\longrightarrow\tau_{\le7}(\mathbb S/5^r)
		\longrightarrow H(\mathbb Z/5^r).
		$$
		Since $\pi_0(e)$ is surjective, the homotopy exact sequence shows that the fibre of $e$ lies in $\A$. Thus $e$ is an epimorphism in $\A$.
		Let $\partial$ be the boundary of the associated short exact sequence. Exactness gives $w=(\Sigma v)\partial$ for some $v\colon\ker e\to\Sigma^{n-1}Y$.
		The induction hypothesis and the Yoneda product formula give $w\in\operatorname{Im}\theta^n_{\A;X,Y}$.
	\end{proof}
	
	\begin{proposition}\label{prop:spectra-tilts}
		Let $\P^{\perp_{\A}}=\{X\in\A\mid\Hom_{\A}(P,X)=0\text{ for all }P\in\P\}$.
		The following two torsion pairs in $\A$ are nonsplitting and satisfy \condref{P}.
		For each pair, let $G$ be the functor of Theorem~\ref{thm:derived}.
		\begin{enumerate}
			\item For $(\Sigma^7\P,\P)$, condition \condref{Q} fails and $G$ is not a triangle equivalence.
			\item For $(\P,\P^{\perp_{\A}})$, condition \condref{Q} holds and $G$ is a triangle equivalence.
		\end{enumerate}
	\end{proposition}
	\begin{proof}
		By Proposition~\ref{prop:spectra-local} and Theorem~\mainthmref{A}, the map $\theta^2_{\A;X,Y}$ is surjective for all $X,Y\in\A$. Hence every torsion pair in $\A$ satisfies \condref{P}.
		
		(1) Postnikov orthogonality and $\A=\Sigma^7\P*\P$ give the first torsion pair.
		Consider the Postnikov triangle
		\begin{equation}\label{eq:spectra-moore-truncation}
			\Sigma^7H(\mathbb Z/5)\longrightarrow\tau_{\le7}(\mathbb S/5)
			\longrightarrow H(\mathbb Z/5)\xrightarrow{\delta}\Sigma^8H(\mathbb Z/5).
		\end{equation}
		In $\SH$, the composite $\mathbb S\to\mathbb S/5\to\tau_{\le7}(\mathbb S/5)$ induces a surjection $\pi_7(\mathbb S)\twoheadrightarrow\mathbb Z/5$ by the Moore triangle.
		If $\delta=0$, $\tau_{\le7}(\mathbb S/5)$ would be isomorphic to $H(\mathbb Z/5)\oplus\Sigma^7H(\mathbb Z/5)$.
		Every map from $\mathbb S$ to this direct sum factors through $H(\mathbb Z/5)$ since $\pi_0(\Sigma^7H(\mathbb Z/5))=0$, and hence induces zero on $\pi_7$.
		Thus $\delta\ne0$ and $(\Sigma^7\P,\P)$ is a nonsplit torsion pair on $\A$.
		
		Since $\Hom_\C(\Sigma^7\P,\Sigma^2\P)=0$, every object of the tilt $\Sigma\P*\Sigma^7\P$ is isomorphic to $\Sigma P_1\oplus\Sigma^7P_2$ for some $P_1,P_2\in\P$.
		By \eqref{eq:five-primary-hom-gap},
		$\Hom_\C(\Sigma P_1,\Sigma^8H(\mathbb Z/5))=0=\Hom_\C(H(\mathbb Z/5),\Sigma^7P_2)$.
		Hence $\delta$ cannot factor through an object of the tilt. This violates condition~(4) of Theorem~\mainthmref{B}, proving~(1).
		
		(2) First we prove that $(\P,\P^{\perp_{\A}})$ is a torsion pair in $\A$.
		The homotopy exact sequence shows that $\pi_0$ and $\pi_7$ are exact on $\A$.
		Hence $\P=\ker\pi_7$ is a Serre subcategory of $\A$.
		For any $X\in\A$, choose a subobject $T\subseteq X$ in $\P$ such that $|\pi_0(T)|$ is maximal.
		Such a choice is possible since $\pi_0(T)$ is a subgroup of the finite group $\pi_0(X)$.
		If there were a nonzero morphism $f\colon P\to X/T$ with $P\in\P$, then the inverse image of $\operatorname{Im}f$ in $X$ would be a subobject in $\P$ strictly containing $T$.
		Its zeroth homotopy group would have order $|\pi_0(T)|\cdot|\pi_0(\operatorname{Im}f)|>|\pi_0(T)|$, contradicting maximality.
		Thus $X/T\in\P^{\perp_{\A}}$, as required.
		
		Applying $\Hom_\C(H(\mathbb Z/5),-)$ to \eqref{eq:spectra-moore-truncation} gives
		$\Hom_\C(H(\mathbb Z/5),\tau_{\le7}(\mathbb S/5))=0$ by \eqref{eq:five-primary-hom-gap}, since $\delta\ne0$ and $\operatorname{End}_\C(H(\mathbb Z/5))\cong\mathbb F_5$.
		Every object of $\P$ has a finite filtration with factors $H(\mathbb Z/5)$, so $\tau_{\le7}(\mathbb S/5)\in\P^{\perp_{\A}}$.
		As in the proof of Proposition~\ref{prop:spectra-local}, reduction induces an isomorphism on $\pi_7$ and the quotient $\mathbb Z/25\to\mathbb Z/5$ on $\pi_0$. The homotopy exact sequence thus identifies the fibre of the truncated reduction with $H(\mathbb Z/5)$, giving the torsion decomposition
		\begin{equation}\label{eq:spectra-moore-reduction}
			0\longrightarrow H(\mathbb Z/5)\longrightarrow\tau_{\le7}(\mathbb S/25)
			\longrightarrow\tau_{\le7}(\mathbb S/5)\longrightarrow0.
		\end{equation}
		Applying $\pi_0$ to \eqref{eq:spectra-moore-reduction} gives the nonsplit sequence $0\to\mathbb Z/5\to\mathbb Z/25\to\mathbb Z/5\to0$, so \eqref{eq:spectra-moore-reduction} does not split.
		
		Finally, let $F\in\P^{\perp_{\A}}$ and $T\in\P$. Since $\Hom_\C(\Sigma^7H\pi_7(F),\Sigma T)=0$, the Postnikov triangle of $F$ shows that every $F\to\Sigma T$ factors through $H\pi_0(F)$.
		As $H\pi_0(F)\in\P\subseteq\Sigma(\P^{\perp_{\A}})*\P$, condition~(4) of Theorem~\mainthmref{B} holds, proving~(2).
	\end{proof}
	
	\medskip
	\noindent\textbf{Declaration of AI use.} In preparing Section~\ref{sec:spectra-example}, we used OpenAI's GPT to help identify an example in the stable homotopy category of spectra.

	\par\bigskip
	\noindent
	\begin{minipage}{\textwidth}
		\normalfont\normalsize
		\textbf{Wei Hu}\\
		School of Mathematical Sciences, Beijing Normal University\\
		Beijing 100875, China\\
		E-mail: \href{mailto:huwei@bnu.edu.cn}{huwei@bnu.edu.cn}

		\bigskip
		\textbf{Junpeng Ren}\\
		School of Mathematics and Statistics, Northeast Normal University\\
		Changchun 130024, China\\
		E-mail: \href{mailto:renjp@nenu.edu.cn}{renjp@nenu.edu.cn}

		\bigskip
		\textbf{Zheng-Gang Wu}\\
		School of Mathematical Sciences, Beijing Normal University\\
		Beijing 100875, China\\
		E-mail: \href{mailto:202631130011@mail.bnu.edu.cn}{202631130011@mail.bnu.edu.cn}
	\end{minipage}
\end{document}